\PassOptionsToPackage{table}{xcolor}
\documentclass[journal,twocolumn]{IEEEtran}

\usepackage[T1]{fontenc}
\usepackage{cmap}
\usepackage{textcomp}

\usepackage{amsmath,amsfonts,amssymb,amsthm}
\usepackage{bm}
\usepackage{graphicx}
\usepackage{booktabs}
\usepackage{array}
\usepackage{tabularx}
\usepackage{multirow}
\usepackage{makecell}
\usepackage{stfloats}
\usepackage{siunitx}
\usepackage{caption}
\usepackage{algorithm}
\usepackage{algpseudocode}
\usepackage{enumitem}
\usepackage{tikz}
\usetikzlibrary{shapes.geometric, arrows.meta, positioning, fit, backgrounds,
                calc, decorations.pathreplacing, shapes.multipart}

\usepackage{cite}
\usepackage{url}
\usepackage[hidelinks]{hyperref}
\usepackage{balance}
\usepackage{subfiles}

\theoremstyle{plain}
\newtheorem{theorem}{Theorem}
\newtheorem{lemma}[theorem]{Lemma}
\newtheorem{proposition}[theorem]{Proposition}
\newtheorem{corollary}[theorem]{Corollary}
\theoremstyle{definition}
\newtheorem{definition}[theorem]{Definition}
\newtheorem{assumption}{Assumption}
\newtheorem{problem}{Problem}
\theoremstyle{remark}
\newtheorem{remark}[theorem]{Remark}

\newcommand{\Ad}{\operatorname{Ad}}
\newcommand{\ad}{\operatorname{ad}}
\newcommand{\Log}{\operatorname{Log}}
\newcommand{\Exp}{\operatorname{Exp}}

\newcommand{\seof}{\mathfrak{se}(2)}
\newcommand{\SEof}{SE(2)}
\newcommand{\Dss}{\bar D_{W}}
\newcommand{\LF}{L_{\mathcal{F}}}

\newcolumntype{Y}{>{\centering\arraybackslash}X}
\newcolumntype{Z}[1]{>{\hsize=#1\hsize\raggedright\arraybackslash}X}

\usepackage{xcolor}
\newcommand{\needcite}[1]{}
\newcommand{\authorcheck}[1]{}
\newcommand{\evidencegap}[1]{}
\newcommand{\todo}[1]{}

\let\origincludegraphics\includegraphics
\renewcommand{\includegraphics}[2][]{%
  \IfFileExists{#2}{\origincludegraphics[#1]{#2}}%
  {\fbox{\parbox{0.8\linewidth}{\centering\small Missing figure:\\ \path{#2}}}}%
}

\begin{document}

\title{Cable-Constraint Fusion for GNSS-Denied Multi-Vessel Towing:\\
Distributed Load-Pose Estimation and the Price of Staleness}

\author{Hadi Hajieghrary$^{1}$
\thanks{$^{1}$Hadi Hajieghrary \{{\tt\small Hadi.Hajieghrary@gatech.edu}\} is a graduate student at  Georgia Institute of Technology, Atlanta, Georgia.}}

\markboth{IEEE Transactions on Automation Science and Engineering}%
{Cable-Constraint Fusion for GNSS-Denied Multi-Vessel Towing}
\pdfstringdefDisableCommands{\def\Sigma{Sigma}}

\maketitle

\begin{abstract}
Autonomous vessels towing a shared load through a confined harbor cannot measure the load pose: quay walls block satellite positioning, and no vessel
sees the load. The towing cables supply that measurement: a taut cable turns a vessel's odometry into the load's motion through a locally computable map, and a distributed filter fuses $\tau$-stale packets from neighbors into the estimate. Two results follow. The residual ambiguity is exactly one global $SE(2)$ gauge no fusion rule can remove, so one absolute fix at one vessel corrects the whole fleet through packet exchange alone. More surprising: delayed fusion pays a first-order price for staleness, not the smooth, second-order cost expected, set by the transport mismatch the lag commits between reconstructions---steepest at the lags assumed safe. We derive this exactly, prove the first-order expansion under stated conditions, and confirm it event by event on two numerically independent plants. The remedy, three extra scalars per packet, provably halves the leading coefficient under smooth motion and empirically removes $45$--$71\%$ of the excess on the reduced plant, $15$--$27\%$ on the multibody plant. The coefficients are architecture-specific and simulation-only; the estimator assumes co-located attachments while the multibody plant retains $3.24$--$\SI{4.00}{\meter}$ offsets.

\emph{Note to Practitioners}---Harbor towing jobs such as caisson placement,
float-over installation and ship assist put several tugs on one heavy load inside
a basin where satellite positioning is unreliable. Existing automation for tug
fleets allocates towing forces and controls berthing on the assumption that
somebody is already measuring the load pose---by differential satellite positioning where the sky is open, by quay-mounted laser or radar on final approach, or acoustically---and none of those is available mid-basin. This paper shows that the towing cables themselves can carry that information: a vessel that measures the direction of its own cable and exchanges ordinary, delayed packets with its peers can maintain a running estimate of the load pose. That estimate is mutually consistent but free to drift as a whole---by tens of meters over a $\SI{400}{\second}$ denial in our runs---until one surveyed dock marker, seen by one vessel, supplies position and heading together and corrects the whole fleet; a marker giving position alone would not remove the heading component. No inter-vessel ranging is needed; packet timestamps must reach a shared timebase within the tolerance reported in Appendix~\ref{app:config}. Communication delay carries a measurable price we quantify, so latency can be traded against load-pose
accuracy. What this paper does \emph{not} do is close the automation loop: the
estimate is never fed to a controller here, so nothing below shows that supplying the load pose is sufficient to remove the crewed coordinator, and we state no accuracy requirement for any named operation. An integrator must supply that requirement and check it against the accuracy reported in
Section~\ref{sec:res_dock}. The method assumes cables stay taut, assumes
co-located attachments in the evaluated configuration, and is validated only in
simulation.
\end{abstract}


\section{Introduction}
\label{sec:introduction}

\begin{figure*}[!t]

\centering

\includegraphics[width=0.85\textwidth]{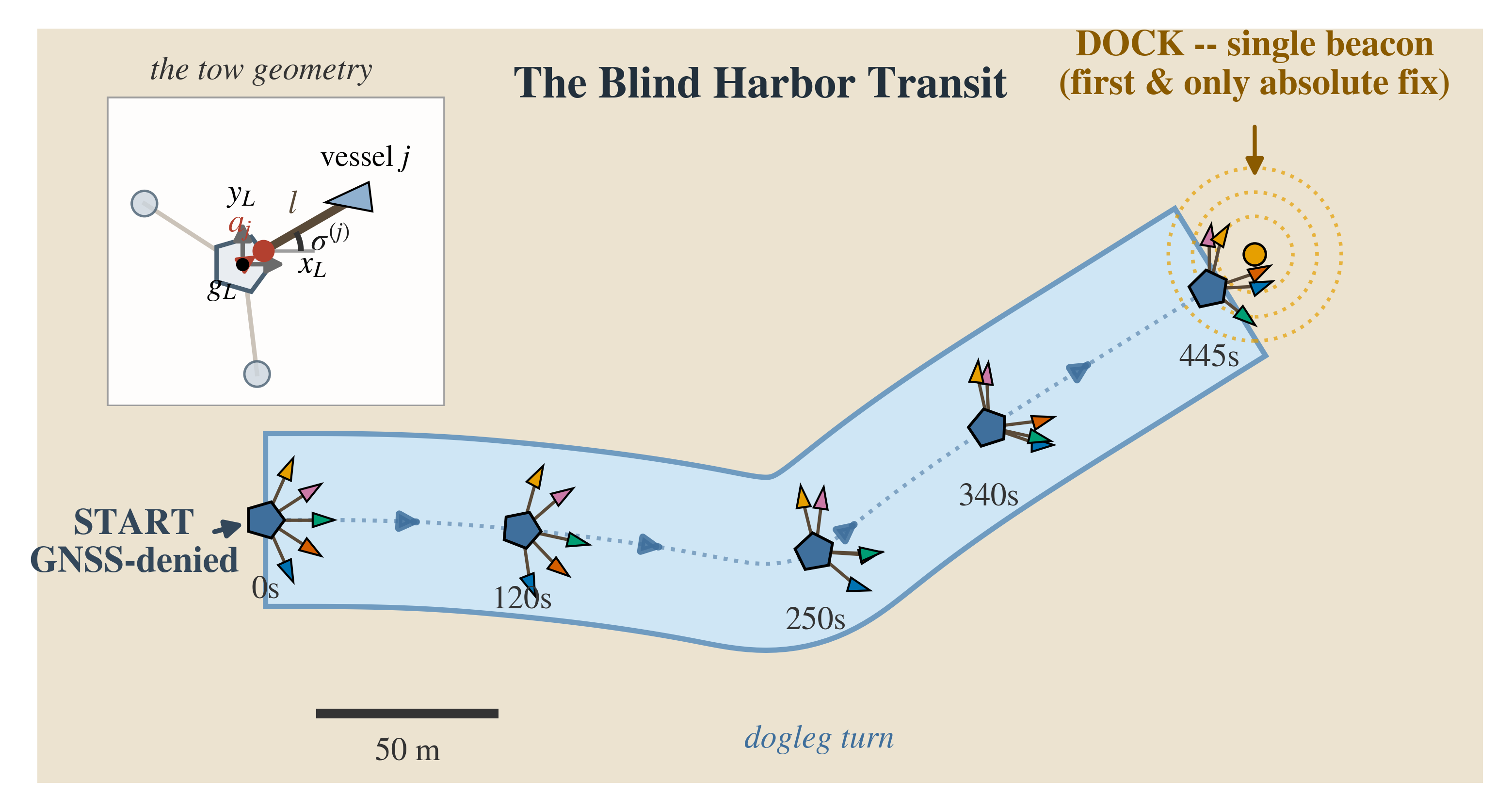}

\caption{The blind harbor transit. Five autonomous surface vessels tow a $\SI{2500}{\kilogram}$ pentagon caisson on taut $\SI{12}{\meter}$ cables through a GNSS-denied channel with a dogleg, from a start with no absolute fix to a dock where a single surveyed fiducial---visible to one vessel---supplies the first and only absolute $\SEof$ fix, position \emph{and} heading. Orientation is required: Corollary~\ref{cor:pin} needs a full-rank vertex potential, and a position-only beacon does not by itself remove the yaw component of the gauge. Tow formations are drawn at five instants of a recorded transit (multibody run, seed~3, world ENU); the channel outline and beacon range rings are schematic. Inset: the constraint geometry in the load frame $g_L$---attachment point $a_j$, taut cable of length $l$, and the load-frame cable direction $\sigma^{(j)}$, the body-frame direction being $\sigma^{(j)}_j$---through which a vessel converts its own odometry into a load-frame twist.}

\label{fig:transit}

\end{figure*}

Harbor towing operations employ multiple tugs on a single heavy load within a confined basin. Typical tasks include caisson placement in breakwater construction, float-over installation, and ship assist. Crewed vessels execute these operations under continuous voice coordination. The primary barrier to automation is epistemic, not actuation. Quay walls, gantries, and the assisted ship's hull occlude the sky in the most constrained regions of the basin. The same structures degrade acoustic ranging. For most of a transit, no vessel possesses an independent estimate of the load pose.

Existing automation efforts for tug fleets address control allocation. Supervisory architectures distribute towing forces and angles across tugs under environmental disturbance~\cite{du2021towing}. Surveys of autonomous tugboat operation for berthing categorize the recognition, decision, modeling, and control stack under development~\cite{choi2023tugboat}. Each architecture assumes that the pose of the towed body is available from real-time kinematic or differential satellite positioning where sky view is available, from quay-mounted laser or radar on final approach, or from acoustic ranging. Decentralized estimation provides a complementary capability in principle. Modern systems fuse inter-robot observations under bandwidth and outlier constraints~\cite{choudhary2017distributed, lajoie2020doorslam, tian2022kimeramulti}. These systems require direct relative sensing between vehicles. This requirement is not met by a tow fleet distributed around a caisson in a confined basin.

The only exploitable structure is the coupling imposed by the taut cables. A taut cable and its departure direction suffice to map a vessel's own motion into the load frame, under the assumption that the formation shape evolves slowly relative to the fusion window. All information the fleet possesses about the load is mediated through the cables and inter-agent communication. Prior work addresses cooperative transport of cable-attached loads as a control problem in which the cables apply force to a payload and localization is supplied externally~\cite{sreenath2013dynamics,tognon2018aerial}. The converse estimation problem remains open. The question is what measurements the cables supply when no external system provides a pose, and what cost is incurred when the associated packets are delayed. We define the price of staleness as the excess terminal-window disagreement incurred by lag, $\Dss(\tau)-\Dss(0)$ of~\eqref{eq:dbarw}, together with its order in $\tau$. The second component is not an implementation detail. A fusion rule that incorporates a $\tau$-stale packet must extrapolate a neighbor's motion across the lag. The rate at which this extrapolation degrades determines whether a communication latency budget is a design parameter with a quantifiable cost or a variable discovered in deployment.

We define the regime as the blind harbor transit (Fig.~\ref{fig:transit}). No global navigation satellite system fix is available along the route. No relative-pose sensing is available between vessels. Each vessel observes only its own odometry and the direction of its own cable. A single surveyed dock marker is visible to one vessel on final approach. Three geometric properties determine the estimation difficulty. First, sensing is purely local and referenced to a distinct body frame at each vessel. The fused estimate is determined only up to a common $\SEof$ transformation. This gauge is intrinsic to GNSS denial. Second, the inter-vessel channel is latency-bound. A rule that fast-forwards a stale packet compares it against a disagreement not induced by the lag. The cost of latency is not the quadrature error associated with extrapolating a smooth motion. Finally, absolute correction arrives at a single agent, intermittently. A single anchor must remove the fleet-wide gauge through fusion.

The taut-cable constraint renders the fleet kinematics trivial. Each vessel's world pose factors as the load pose composed with a map determined by the constraint geometry. Each agent can convert its own odometry into a load-frame twist via a locally computable, shape-dependent adjoint, and can estimate the load pose from measured quantities. DIEKF-$\Sigma$ is constructed on this factorization and applies the map both to propagate its own estimate and to advance a $\tau$-stale neighbor packet to the present instant. The contribution is the reconstruction and its staleness cost. The invariant filter~\cite{barrau2017iekf,hartley2020contact} and the covariance-intersection machinery~\cite{julier1997nondivergent} are employed but not contributed. The inter-agent step is a fixed-gain geometric consensus mean with a covariance heuristic inspired by CI. Section~\ref{sec:covariance} states why no consistency guarantee transfers. The residual of the executed rule is defined by the current inter-agent disagreement. Any lag-independent difference between two agents' reconstructed twists, arising from odometry noise, bias error, or shape error, enters the residual at first order. This estimate-level channel, together with the smooth-motion term, determines the staleness cost analyzed below.

This paper makes three contributions.

\begin{enumerate}[leftmargin=*]

\item We derive from the taut-cable constraint a locally computable, shape-dependent reconstruction of the load twist from a vessel's own odometry (Lemma~\ref{lem:triv}), and evaluate its common-attachment specialization $a_j\equiv0$ throughout: the offset term is derived and analyzed but not exercised by any reported result, and Section~\ref{sec:res_floor} measures the error that specialization commits on a plant with $\SI{3.24}{\meter}$ to $\SI{4.00}{\meter}$ moment arms. We also establish what the declared sensor suite can and cannot supply for reconstruction: Proposition~\ref{prop:zetarel} shows the same-instant constraint identity cannot, by itself, deliver the load's angular rate. The production filter therefore evaluates the reduced reconstruction with the shape-motion correction disabled. Section~\ref{sec:method} builds the distributed invariant filter that carries stale neighbour packets forward with it, and Section~\ref{sec:res_ablation} measures what the reconstruction is worth: ablating it while retaining the entire fusion path costs progressively more as packets age, its truth-referenced penalty crossing over inside the tested range---the ablation is $0.761\times$, i.e.\ $24\%$ \emph{better}, at $\tau=\SI{0.1}{\second}$, and only from $\SI{0.2}{\second}$ does the reconstruction lead, at $1.13\times$ rising to $2.11\times$ at $\SI{0.8}{\second}$ and its disagreement penalty from $4.4\times$ to $11.8\times$. What the reconstruction earns, it earns under staleness.

\item We show that the inter-agent fusion residual is consistent modulo exactly one global $\SEof$ gauge (Theorem~\ref{thm:gauge}), so one agent with an absolute channel removes it fleet-wide (Corollary~\ref{cor:pin}). Both halves are measured: a single $\SI{5}{\hertz}$ dock fiducial at one of five vessels propagates through fusion alone with a network diffusion constant of $\SI{4.0}{\second}$ across three dock transits (Section~\ref{sec:res_pinning}), and an observability test on the executed nine-state error vector returns the gauge as the load-block component of its kernel, with ten additional auxiliary null directions stated explicitly (Section~\ref{sec:res_pinning}).

\item We characterize the residual of the delayed-fusion rule as a base-point term, a first-order channel driven by estimate-level twist disagreement and a second-order channel driven by smooth motion (Proposition~\ref{prop:exact}), prove it identically zero at a stated design point, and give an endpoint-averaged transport whose deterministic residual is $O(\tau^3)$ with its first-order coefficient exactly halved (Proposition~\ref{prop:endpoint}). The decomposition predicts that the closed-loop terminal-window disagreement contains the first-order channel; paired runs at matched noise on two numerically independent plants confirm it, resolving a strictly positive linear cross term $c_1=0.056\,[0.030,0.083]$ and $0.999\,[0.843,1.209]$ against a transport energy an order of magnitude smaller at the shortest lag tested, which overtakes it beyond $\tau\approx\SI{0.5}{\second}$ (Section~\ref{sec:res_floor}). \end{enumerate}

\section{Related Work}
\label{sec:related_work}

Existing literature on multi-tug automation addresses the coordination layer, in which a supervisory controller allocates towing forces and angles across tugs under environmental disturbance, while per-tug controllers execute these commands~\cite{du2021towing}. Surveys of autonomous tugboat operation for berthing enumerate the recognition, decision, modeling, and control stack constructed around this layer~\cite{choi2023tugboat}. These architectures assume access to a measurement of the towed body's pose. No such measurement is available mid-basin. Consequently, a crewed coordinator remains necessary in operations where actuation has been automated for years.

The error geometry of our estimator is taken from invariant filtering on Lie groups, to which we contribute nothing. For group-affine systems the estimation error obeys a trajectory-independent, log-linear equation, which yields an invariant extended Kalman filter with strong consistency properties~\cite{barrau2017iekf,barrau2018annrev} and, in its equivariant generalization, a design principle covering a wider class of symmetries~\cite{vangoor2023eqf}; the construction has been carried to cooperating robots~\cite{roumeliotis2002distributed}, and we adopt the $\SEof$ error algebra the literature standardizes~\cite{sola2018micro}. The family has been most successful where a physical constraint anchors the filter, as in contact-aided estimation for legged robots, where a foot-contact hypothesis supplies information the proprioceptive chain alone does not~\cite{hartley2020contact}. The difference lies in what the constraint provides and where it applies. A contact hypothesis anchors the filter at a frame the robot itself occupies, and it does so without delay; here each agent reconstructs a \emph{load}-frame twist from its own odometry through a non-orthogonal, shape-dependent adjoint, and applies that reconstruction to a neighbor's packet across a lag. We study the cost of stale reconstruction.

Decentralized fusion supplies the machinery for combining such estimates and, in its modern form, an assumption this regime removes. Distributed simultaneous localization and mapping systems fuse rich inter-robot observations under bandwidth, privacy, and outlier constraints~\cite{choudhary2017distributed,lajoie2020doorslam,tian2022kimeramulti}, and they obtain those observations by direct relative sensing between robots. Recent systems reduce multi-robot visual--inertial communication through edge assistance~\cite{liu2024edge}, while relative-pose estimation studies make frame-observability assumptions explicit in $SE(2)$~\cite{shin2024relative}. When cross-correlations are unknown, covariance intersection fuses consistently at a price in conservatism~\cite{julier1997nondivergent}, and inverse covariance intersection lowers that price where the common information admits a bound~\cite{noack2017ici}. We retain a covariance-intersection path in full but report its conservatism as a measured property rather than assert it, because the mean update is fixed-gain and the guarantee does not carry across that decoupling (Section~\ref{sec:covariance}). Latency, finally, is classically an out-of-sequence-measurement problem, solved exactly by reordering or reconstruction~\cite{barshalom2002oosm} or absorbed into a smoothing back end that re-linearizes the affected window~\cite{kaess2012isam2}. Here it is deliberately not compensated: the fusion rule fast-forwards a stale packet, and the campaign measures what that choice costs and what it buys. Two comparators this positioning invites are absent from our evaluation---a delayed centralized invariant filter and a fixed-lag smoother---and their absence bounds what the ablations of Section~\ref{sec:res_ablation} establish.

The gauge statement of Section~\ref{sec:gauge} has two independent antecedents, and the contrast with each is different. Within estimation, the observability-constrained line established that evaluating Jacobians at the latest estimates enlarges the observable subspace of the linearized system beyond the true one---for extended-Kalman-filter mapping~\cite{huang2010ocekf} and for multi-robot cooperative localization~\cite{trawny2011ocekf}---and that the remedy is to constrain the estimator to respect the unobservable directions. That work identifies the unobservable subspace for particular vehicle systems and protects it algorithmically; we identify it structurally as the kernel of a constraint-induced sheaf Laplacian over an arbitrary communication graph, which allows the pinning statement to be read off a single object rather than re-derived per configuration. Within applied topology, a cellular sheaf carries a Laplacian whose kernel is its space of global sections~\cite{hansen2019spectral}; with orthogonal restriction maps, that operator is the connection Laplacian of rotational synchronization~\cite{singer2011angular}, whose anchored ambiguity is the gauge structure of certifiably correct pose-graph synchronization~\cite{rosen2019sesync}. Our restriction maps are neither abstract, learned, nor orthogonal: they are the adjoints of a constraint trivialization, parametrized by a time-varying formation shape, which is why the resulting operator is a shape-dependent congruence of the graph Laplacian rather than a connection Laplacian.

Cooperative transport of cable-attached loads has been studied chiefly from the control side and under assumed external localization, both for payloads suspended from aerial teams~\cite{sreenath2013dynamics} and for the internal forces that decide equilibrium, stability, and passivity in cable co-manipulation~\cite{tognon2018aerial}. Recent tether models also show why a straight, massless cable is a substantive approximation for underwater and marine systems~\cite{filliung2024catenary}. We ask the converse question, and the gap addressed here is estimation from the constraint itself: the cable trivialization supplies a load-frame twist, while delayed decentralized fusion determines how that locally reconstructed information propagates through the fleet.

\section{Problem Formulation}
\label{sec:problem}

\subsection{Notation and the Constrained System}
\label{sec:notation}

Throughout, $g=(R(\theta),p)\in\SEof$ is a planar pose, $\seof\ni\xi=(v_x,v_y,\eta)$ a body twist with $\eta$ the yaw rate, and $\Exp$ and $\Log$ the group exponential and its inverse in the convention of~\cite{sola2018micro}. The adjoint is
\begin{equation}
\label{eq:adjoint}
\Ad_{(R,t)}=\begin{bmatrix} R & Jt\ 0 & 1\end{bmatrix},
\qquad Jt=(t_y,-t_x)^\top ,
\end{equation}
and $\ad_\xi$ denotes the algebra adjoint. Hats mark estimates. Three distinct matrices are written with a $J$ in this paper and are never interchangeable: the $J$ of~\eqref{eq:adjoint}; the right-Jacobian factor $J_r$ of Proposition~\ref{prop:exact}; and, in the appendix only, the $SO(2)$ generator $\mathcal{J}$, which carries the opposite sign, $Jt=-\mathcal{J}t$.

A rigid load of pose $g_L\in\SEof$ is towed by $N$ agents joined to it by taut cables of length $l$, communicating over a connected graph $\mathcal{G}$. Agent $j$ attaches at an offset $a_j$ that is constant in the load frame; its cable leaves the load at load-frame direction $\sigma^{(j)}$ and meets the vessel at body-frame direction $\sigma^{(j)}_j$, and the pair $s_j=(\sigma^{(j)},\sigma^{(j)}_j)$ is agent $j$'s \emph{channel shape}. Both angles describe the ray pointing \emph{from} the attachment \emph{to} the vessel, which is the convention the heading relation below requires; a fairlead sensor reading the bearing to the load measures that direction plus $\pi$, and an implementation must add the offset. The inset of Fig.~\ref{fig:transit} shows this geometry. Agent $j$ observes its own body twist $\zeta_j$ by odometry and its own $\sigma^{(j)}_j$ directly. It observes nothing about any other agent and nothing about $g_L$.

\subsection{Constraint Trivialization and the Estimation Sheaf}
\label{sec:trivialization}

The taut constraint factors the fleet's motion, and this factorization converts the mechanical coupling into a measurement channel.

\begin{lemma}[Trivialization; locally computable edge maps]
\label{lem:triv}
With $a_j$ expressed in the load frame and constant on the rigid load, agent $j$'s world pose factors as
\begin{equation}
\label{eq:triv}
g_j = g_L,\tilde m(s_j,a_j),\qquad \tilde m(s_j,a_j)=T(a_j),m(s_j),
\end{equation}
with $T(a_j)=(I,a_j)$ the attachment translation and $m(\sigma,\sigma_i)=(R(\sigma-\sigma_i),,l(\cos\sigma,\sin\sigma))$. Equation~\eqref{eq:triv} reproduces the cable-length constraint, the world cable angle $\phi_w=\theta+\sigma$, and the heading relation $\theta_j=\theta+\sigma^{(j)}-\sigma^{(j)}_j$ identically; $a_j=0$ recovers the common-attachment case $g_j=g_L,m(s_j)$. Consequently, $g_i^{-1}g_j=\tilde m(s_i,a_i)^{-1}\tilde m(s_j,a_j)$ is independent of $g_L$, and each agent constructs a local load-pose estimate from its own pose and shape estimates as $g_L=g_j,\tilde m(s_j,a_j)^{-1}$. Differentiating~\eqref{eq:triv} gives the corresponding twist relation

\begin{equation}
\label{eq:twistrecon}
\xi=\Ad_{\tilde m_j}\bigl(\zeta_j-\zeta_{\text{rel},j}\bigr),
\qquad
\zeta_{\text{rel},j}=\bigl(m(s_j)^{-1}\dot m(s_j)\bigr)^{!\vee},
\end{equation}
In this relation, the constant attachment $T(a_j)$ cancels from the shape-rate term. The load twist is reconstructed from agent $j$'s own body twist by a map computable from its own shape alone.
\end{lemma}

Equation~\eqref{eq:twistrecon} gives the general offset form. The estimator constructed and evaluated in this paper is the common-attachment specialization $a_j\equiv0$, in which $\tilde m_j=m(s_j)$ and the reconstruction is $\Ad_{m(s_j)}$ alone. Section~\ref{sec:transport} states the rationale for this choice, and Section~\ref{sec:res_floor} quantifies the cost of this specialization on a plant with non-co-located attachments. All subsequent constructions—the sheaf, the gauge, the staleness analysis—are written for general $a_j$ and specialize without modification. No production result employs the general-offset estimator. The levered diagnostic arm does, and Sections~\ref{sec:baselines} and~\ref{sec:res_floor} report it accordingly.

The maps identifying neighboring belief spaces are locally computable functions of the constraint geometry, not exogenous calibration data. Under GNSS denial, $g_j$ resides in a drifting odometric frame. Consequently, the estimates \eqref{eq:triv} are defined only up to one common $\SEof$ transformation, as made precise in Theorem~\ref{thm:gauge}. We write $\tilde m_j := \tilde m(s_j,a_j)$. Every object below reduces to its common-attachment form under $a_j\equiv 0$.

We assume each vessel calibrates its odometric frame to a shared operational frame before GNSS denial and retains that fixed transformation during the transit. The subsequent odometric errors drift independently. All transmitted $\hat G_j$ remain coordinates in the common chart. In the absence of these known pre-denial transformations, the system acquires additional frame gauges, and Theorem~\ref{thm:gauge} does not describe the resulting estimation problem.

\begin{definition}[Estimation sheaf and sheaf Laplacian]
\label{def:sheaf}
The estimation sheaf $\mathcal{F}\Sigma$ over $\mathcal{G}$ has vertex stalks $\mathcal{F}\Sigma(j)=\seof\oplus\mathbb{R}^2$, carrying agent $j$'s \emph{own-frame} error $\oplus$ its shape error; edge stalks $\seof$, carrying load-frame errors; and restriction maps $P_{j\triangleright e}=\Ad_{\tilde m_j}!\circ\pi_L$ with $\pi_L$ the projection onto the first block. With coboundary $(\delta x)e=P{i\triangleright e}x_i-P_{j\triangleright e}x_j$ and unit edge weights $W_e=I_3$, the weighted sheaf Laplacian is $\LF=\delta^\top W\delta\succeq 0$.
\end{definition}

The frames are what make these maps non-trivial. By~\eqref{eq:twistrecon}, agent $j$ carries an own-frame quantity to the load frame through $\Ad_{\tilde m_j}$, so the load-frame error induced by a vertex error $x_j$ is $\Ad_{\tilde m_j}\pi_Lx_j$, and comparing two agents across an edge means comparing those images rather than the coordinates themselves.

Every restriction map factors through $\pi_L$, so the coboundary vanishes identically on the shape block. Consequently, $\LF$ carries a $2N$-dimensional shape nullspace that fusion never constrains. Every spectral statement below concerns the load-block operator $\LF^L$, the restriction of $\LF$ to $\bigoplus_j\seof$. At a common instant, the restriction maps compose exactly around every cycle. The instantaneous sheaf is flat but never unitarily flat, since $\Ad_{\tilde m}$ is not orthogonal. Writing $A=\operatorname{blockdiag}(\Ad_{\tilde m_j})$, the load-block operator is the congruence $\LF^L=A^\top(L_{\mathcal{G}}\otimes I_3)A$ of the graph Laplacian of $\mathcal{G}$. Congruence preserves the dimension of the kernel but not the spectrum. Consequently, the gauge statement of Theorem~\ref{thm:gauge} is coordinate-free, while the spectral gap is not. The gap depends on the shape and attachment geometry through $A$. This dependence distinguishes this operator from the connection Laplacian of a synchronization problem~\cite{singer2011angular}.

\subsection{Gauge Structure and Pinning}
\label{sec:gauge}

What the fleet cannot recover from fusion alone is exactly one object, and it is the same object at every agent.

\begin{theorem}[Residual unobservability is one global gauge]
\label{thm:gauge}
For connected $\mathcal{G}$,
\begin{equation}
\label{eq:kernel}
\ker \LF^L=\bigl\{(\Ad^{-1}_{\tilde m_j}c)_{j\in V}\,:\,c\in\seof\bigr\}
\;\cong\;\seof .
\end{equation}
The harmonic sections of the load-block operator are exactly one common load-frame perturbation seen from each body frame, so the inter-agent load-pose fusion residual is consistent modulo one global $\SEof$ gauge.
\end{theorem}

The gauge is intrinsic to the denial of absolute positioning. No fusion rule, regardless of edge weighting or scheduling, can remove a direction that this coboundary annihilates. Part of the kernel is a modeling choice rather than a physical ambiguity. Definition~\ref{def:sheaf} factors every restriction map through $\pi_L$, producing the $2N$-dimensional shape nullspace. Assembling a shape-carrying coboundary on the deployment geometry with pentagon attachments $|a_j|\in[3.24,4.00]$ meters, $C_5$, and $l=\SI{12}{\meter}$, and evaluating at three or more distinct load twists, collapses the kernel from $3+2N=13$ to $4$. Persistent excitation determines nine of the ten shape coordinates through inter-agent comparison alone. Beyond the $\SEof$ gauge, exactly one direction survives, structured as zero load-block energy at every agent and an equal $\delta\sigma_i$ at all five. This is a common shift of the body-frame cable angle that no comparison of load-pose estimates can detect. Consequently, fusion leaves one $\SEof$ gauge plus one common shape direction under excitation. The $2N$ shape nullspace of Definition~\ref{def:sheaf} is an artifact of freezing shape out of the edge map, not a property of the sensing. The shape errors are outside $\LF^L$ and fusion does not constrain them. Each agent's own direction channel, a per-vertex measurement, addresses them. The measurement is the scalar $z=\sigma^{(j)}_j+n$ with $n\sim\mathcal{N}(0,(1^\circ)^2)$ at $\SI{20}{\hertz}$, so it acts directly on one shape coordinate.

\begin{corollary}[Pinning]
\label{cor:pin}
One agent with an absolute pose channel endows its stalk with a full-rank vertex potential, which no nonzero element of~\eqref{eq:kernel} annihilates, whereupon $\ker(\LF^L+V_{\text{anchor}})=0$: a single anchor removes the gauge. The corollary asserts kernel removal and nothing about rate: $\lambda_{\min}$ of that sum governs a gradient flow generated by the frozen operator, which is not the executed sampled estimator. The shape blocks are unaffected, having never been in $\LF^L$.
\end{corollary}

Each agent’s direction channel supplies the shape information that fusion does not.

\subsection{Assumptions and the Disagreement Metric}
\label{sec:assumptions}

\begin{assumption}[Operating regime]
\label{ass:regime}
(T) All cables remain taut throughout the measurement window; ($\xi$) the agents are in persistent motion with a common load twist $\xi\neq 0$; ($\eta$) the load undergoes a persistent turn, $\eta\neq 0$; (S) the channel shapes $s_j$, and hence the trivialization maps $\tilde m_j$, are frozen across a single fusion window; (U) all fused packets carry a uniform lag $\tau$; and $\mathcal{G}$ is connected.
\end{assumption}

Clause~(T) is checked from the recovered cable-force sign, not from distance alone. Section~\ref{sec:res_impl} reports the result. Clauses ($\xi$) and ($\eta$) are excitation conditions imposed by the commanded motion rather than properties of the plant. The straight-tow control arms deliberately violate ($\eta$) to measure the reference they provide. Clause~(U) is enforced by the protocol on every arm that supplies a reported result. The drop and jitter arms in Table~\ref{tab:plantmodel} deliberately leave the regime. We specify them here for completeness and do not report their results in this paper. Clause~(S) is a modeling convention rather than a plant property. The estimator uses it more strongly than a lag window. Disabling $\zeta_{\text{rel}}$ in~\eqref{eq:slaved} applies a frozen shape at every $\SI{50}{\hertz}$ propagation step for the entire transit, not merely across a fusion window. The realized shape rate bounds this neglect to $\SI{0.011}{\radian\per\second}$ on the deployment plant.

Inter-agent inconsistency is measured by the all-pairs disagreement functional
\begin{align}
\label{eq:disagreement}
D_{\ell_0}=\frac{1}{\binom{N}{2}}\sum_{i<j}\Bigl(&\|\rho_{ij}\|^2+\ell_0^2\psi_{ij}^2\Bigr),\\
&\Log\bigl(\hat G_i^{-1}\hat G_j\bigr)=:(\rho_{ij},\psi_{ij})\in\mathbb{R}^2\times\mathbb{R},
\end{align}
Here, $\rho_{ij}$ and $\psi_{ij}$ are the translation and rotation components of the relative-pose logarithm. The parameter $\ell_0$ is a characteristic length that fixes the translation–rotation exchange rate, required because $\seof$'s coordinates carry different physical units. Every value reported below is $D_{\ell_0=\SI{1}{\meter}}$, written $D(t;\tau)$. Every reported summary is the terminal-window disagreement.
\begin{equation}
\label{eq:dbarw}
\Dss(\tau)=\frac{1}{|W|}\sum_{t\in W}D(t;\tau),
\end{equation}
over the declared terminal window $W$, which is the same physical interval for every lag arm and is evaluated on the same paired noise realization. It is a finite-horizon average, not a stationary expectation, and its uncertainty is taken over independent runs rather than over time samples within a window. $D$ is an inter-agent disagreement rather than a truth error, so truth-referenced error is reported separately throughout Section~\ref{sec:results}.

\subsection{Problem Statement}
\label{sec:problem_statement}

\begin{problem}[Scope and objectives]
\label{prob:main}
Let $N$ agents satisfy Assumption~\ref{ass:regime}, each observing only its own odometry $\zeta_j$ and its own cable direction $\sigma^{(j)}_j$, exchanging $\tau$-stale packets over $\mathcal{G}$ with timestamps in the shared operational timebase and no relative sensing of any kind, and let at most one agent intermittently receive an absolute $\SEof$ fix. Construct per-agent load-pose estimates $\hat G_j$ whose update uses only that agent’s own measurements and the packets on its incident edges, at per-event cost independent of $N$; characterize the residual that delayed fusion introduces on a shared edge; and quantify, over the declared transit horizon and lag grid, the terminal-window disagreement, the truth-referenced error, and the propagation of a single absolute fix through the fleet. No asymptotic convergence, stationarity, or full-system stability claim is made or required here.
\end{problem}

The first objective is a construction, discharged by Section~\ref{sec:method}; the second is the analytical question of Section~\ref{sec:analysis}; the third is measured in Section~\ref{sec:results}. The paper treats lag dependence as its research question: Section~\ref{sec:analysis} identifies the mechanisms that set the order, and Section~\ref{sec:results} measures which of them governs.

\section{The DIEKF-$\Sigma$ Estimator}
\label{sec:method}

\begin{figure}[!t]
\centering
\begin{tikzpicture}[
  blk/.style={draw, rounded corners=2pt, align=center, inner sep=2.5pt,
              minimum height=5mm, text width=60mm},
  sens/.style={blk, draw=blue!60!black, text=blue!35!black},
  est/.style={blk, fill=black!4, text width=58mm},
  arr/.style={-{Latex[length=1.6mm]}, thin},
  node distance=2.2mm]

\node[blk] (plant)
  {\textbf{Plant}: multibody dynamics, contact, cables, drag, thrust};
\node[sens, below=3mm of plant] (sens)
  {odometry \SI{50}{\hertz} $\cdot$ cable direction \SI{20}{\hertz}
   $\cdot$ dock fiducial \SI{5}{\hertz} (one agent)};

\node[est, below=4.5mm of sens] (fus)
  {\textbf{1} consume $\tau$-stale packets $\{\hat G_j,\hat s_j,P_j,t_j\}$
   via~\eqref{eq:composite}; CI $+$ decorrelation};
\node[est, below=of fus] (prop)
  {\textbf{2} invariant propagation, slaved twist~\eqref{eq:slaved}};
\node[est, below=of prop] (dir)
  {\textbf{3} direction update: scalar Joseph};
\node[est, below=of dir] (beac)
  {\textbf{4} fiducial update $+$ Friedland trim (anchored agent only)};
\node[blk, below=4.5mm of beac, fill=black!10, text width=44mm] (out)
  {load-pose estimate $\hat G,\hat P$};

\draw[arr] (plant) -- (sens);
\draw[arr] (sens) -- (fus);
\draw[arr] (fus) -- (prop);
\draw[arr] (prop) -- (dir);
\draw[arr] (dir) -- (beac);
\draw[arr] (beac) -- (out);

\begin{scope}[on background layer]
  \node[draw=blue!60!black, dashed, rounded corners=3pt,
        fit=(fus)(prop)(dir)(beac), inner sep=3.5pt] (bnd) {};
\end{scope}
\node[text=blue!35!black, anchor=west, xshift=2mm,
      fill=white, inner sep=1pt]
  at (bnd.north west) {information boundary};
\end{tikzpicture}
\caption{DIEKF-$\Sigma$ at one agent, in the order the steps are applied. Plant truth reaches the estimator only through the declared sensor models (blue), and the controller consumes odometry and cable direction alone, never the load-pose estimate (Section~\ref{sec:metrics}). Within one tick an agent first consumes the stale neighbor packets at one base point, transported by its \emph{own} constraint-reconstructed load twist and followed by pose-block covariance intersection and decorrelation, then propagates, then applies the direction update; the anchored agent alone closes the tick with the fiducial channel. The numbers match Algorithm~\ref{alg:diekf}.}
\label{fig:arch}
\end{figure}
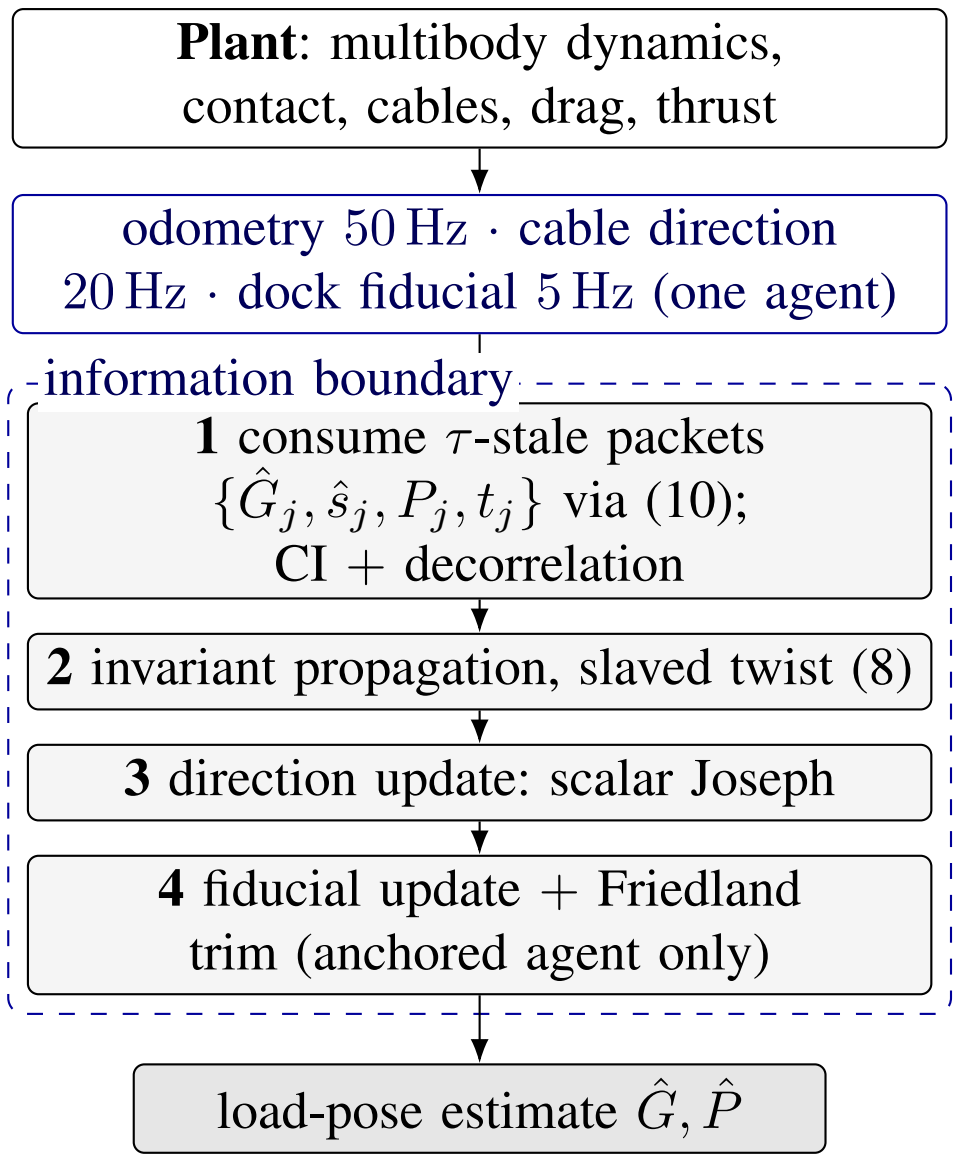

DIEKF-$\Sigma$ is the distributed invariant filter induced by the estimation sheaf of Definition~\ref{def:sheaf}: invariant propagation through a constraint-slaved twist, a scalar Joseph-form direction update, a delayed-fusion step that carries stale packets forward through the same constraint map, and, at the anchored agent, a fiducial channel with a Friedland-type separated observer. Figure~\ref{fig:arch} fixes the execution order and the information boundary.

\subsection{State, Propagation, and Local Updates}

\label{sec:filter_core}

Each agent carries the load-pose estimate $\hat G\in\SEof$; the shape estimate $\hat s=(\hat\sigma,\hat\sigma_i)$; the gyro-integrated heading $\hat\theta_a$; sensor-bias states $(\hat\beta,\hat b_g)$ for surge scale and gyro bias; the load angular rate $\hat\eta$; a Friedland-type drift trim $\hat m_\xi$; and a $9\times 9$ error covariance over

$[\,e_G\,(3)\mid e_s\,(2)\mid e_\beta\mid e_b\mid e_{\theta_a}\mid e_\eta\,]$.

The bias states $\hat\beta$ and $\hat b_g$ carry priors and process noise but are not updated in any campaign reported here. They stay at zero throughout the production runs; only the prior-sampled consistency campaigns draw them from their priors, and there they too remain frozen at that draw. Both plants inject a $1\%$ surge-scale odometry bias that the declared process noise absorbs. The load rate $\hat\eta$ is the degree of freedom Proposition~\ref{prop:zetarel} shows the same-instant identity cannot deliver, and it is carried as a state precisely so that the shape-motion correction has somewhere to draw it from.

The nominal heading and rate dynamics are $\hat\theta_{a,k+1}=\hat\theta_{a,k}+\Delta t(\zeta_\omega-\hat b_g)$ and $\hat\eta_{k+1}=\hat\eta_k+w_{\eta,k}$, with $Q_\theta=2.4\times10^{-7}$ and $Q_\eta=10^{-4}$ as continuous-time random-walk intensities. In production, $\zeta_{\rm rel}=0$, so $\hat\eta$ has no pose coupling and receives no identity update; it becomes operational only in the complete-model diagnostic. This is why the production observability test leaves $\delta\eta$ in its nullspace.

From odometry $\zeta=(\zeta_x,\zeta_y,\zeta_\omega)$ at $\SI{50}{\hertz}$, the bias-corrected vessel twist is $\hat\zeta=(\zeta_x(1-\hat\beta),\ \zeta_y,\ \zeta_\omega-\hat b_g)$, and the load-frame cable angle follows the same-instant identity $\hat\sigma=\hat\sigma_i+\hat\theta_a-\mathrm{yaw}(\hat G)$, which ties the shape estimate to the gauge: a common yaw error rotates every agent's $\hat\sigma$ coherently, which is the rigid gauge orbit of Theorem~\ref{thm:gauge} appearing inside the closed loop. The load twist then follows the slaved model,
\begin{align}
\label{eq:slaved}
\hat\xi=\Ad_{T(a)}\Ad_{m(\hat s)}\bigl(\hat\zeta-\zeta_{\text{rel}}\bigr)+\hat m_\xi,\\
\qquad
\Ad_{T(a)}=\begin{bmatrix} I & Ja\\ 0 & 1\end{bmatrix},\nonumber
\end{align}

with $\zeta_{\text{rel}}=(m^{-1}\dot m)^\vee$ the shape-motion correction, so that~\eqref{eq:slaved} is the estimated form of the constraint reconstruction~\eqref{eq:twistrecon} with the separated drift trim added. Since $\Ad_{T(a)}\Ad_{m(\hat s)}=\Ad_{\tilde m}$ by Lemma~\ref{lem:triv}, propagation runs through exactly the restriction maps of Definition~\ref{def:sheaf}---in the reported configuration at $a\equiv0$, where $\Ad_{\tilde m}=\Ad_{m(\hat s)}$: the geometry of Section~\ref{sec:problem} is not an interpretation laid over the filter but the map the filter evaluates. Pose and covariance propagate as $\hat G\leftarrow \hat G\Exp(\Delta t\,\hat\xi)$ and $\Phi P\Phi^\top+Q$, with $\Phi_{GG}=\Ad_{\Exp(-\Delta t\hat\xi)}$, couplings $\Phi_{G\beta}=-\Delta t\,\Ad_{\tilde m}(\zeta_x,0,0)^\top$, $\Phi_{Gb}=-\Delta t\,\Ad_{\tilde m}(0,0,1)^\top$, and, when the shape-motion correction is active, $\Phi_{G\eta}=\Delta t\,\Ad_{\tilde m}(-l\sin\hat\sigma_i,\,l\cos\hat\sigma_i,\,1)^\top$ (zero otherwise, $\eta$ not entering the slaved twist), and declared $Q_G=\mathrm{diag}(4\times 10^{-2},2\times 10^{-2},10^{-3})\,\Delta t$.

A further coupling $\Phi_{Gs}$ carries the dependence of $\hat\xi$ on $\hat s$; Appendix~\ref{app:config} derives it, the point being that $\hat\sigma$ is reconstructed rather than propagated, so the chain rule places its sensitivity on $\hat\sigma_i$ and on the pose error, whose rotation parts cancel:
\begin{equation}
\label{eq:phigs}
\Phi_{G\sigma}=0,\qquad
\Phi_{G\sigma_i}=\Delta t\,l\,\hat\zeta_\omega
  \bigl(\cos\hat\sigma,\ \sin\hat\sigma,\ 0\bigr)^{\!\top},
\end{equation}

so the shape-to-pose coupling is proportional to the vessel yaw rate---which, with $\zeta_{\text{rel}}$ disabled, is the reconstructed load rate, the bottom row of every $\SEof$ adjoint being $(0,0,1)$---is independent of the shape otherwise, and is identically inert on a straight tow. The same bottom row makes the block independent of the attachment, since $\Ad_{T(a)}$ fixes any vector whose third component vanishes. We verify the block against finite differences of the executed propagation. It is the shape-to-pose coupling only, and not the shape-dynamics rows that carry $\dot{\hat s}$: those remain omitted with $\zeta_{\text{rel}}$, which is why the second shape coordinate stays unobservable in the evaluated configuration (Section~\ref{sec:res_pinning}, Proposition~\ref{prop:zetarel}).

The correction $\zeta_{\text{rel}}$ is disabled on both plants, for two reasons that should not be conflated. Proposition~\ref{prop:zetarel} covers the $\eta$-row alone: there the same-instant identity is circular and supplies no information. The translation row is \emph{not} circular---$\dot\sigma$ follows from $\hat\zeta_\omega-\hat\xi_\eta+\dot{\hat\sigma}_i$ with $\hat\xi_\eta$ a carried state---and the operative objection there is different: evaluating it requires differentiating a $1^\circ$ direction measurement at $\SI{20}{\hertz}$, and the resulting noise amplification is what makes the channel measurably unstable under persistent turns. Running it off on both plants removes one configuration difference between them.

The direction channel is a $\SI{20}{\hertz}$ scalar Joseph-form update on $\hat\sigma_i$ with noise $1/\kappa$, $\kappa=1/(1^\circ)^2=3.28\times10^{3}\,\mathrm{rad}^{-2}$. It writes the shape state and covariance only, leaving the pose continuous---which matters for the hypotheses of Section~\ref{sec:analysis}, since only the fusion and fiducial channels reset $\hat G$. The implementation also includes an identity update that enforces trivialization as a soft measurement and writes the pose; it is gated by the shape-motion correction and is therefore inactive, with $\zeta_{\text{rel}}$, in every run reported here.

The absolute channel is a dock fiducial, modeled as a surveyed marker with observable orientation, equivalently a short-baseline pair, yielding a full $\SEof$ measurement $Z$ with three-degree-of-freedom residual $r=\Log(\hat G^{-1}Z)$. We model the fix and not the marker detection, and the pinning results are stated for this channel. It is available at $\SI{5}{\hertz}$ to the anchored agent only, with $R_b=\mathrm{diag}(\sigma_{xy}^2,\sigma_{xy}^2,\sigma_\theta^2)$, $\sigma_{xy}=\SI{0.05}{\meter}$ and $\sigma_\theta=0.5^\circ$, and enters as a full Joseph update on the pose block with the bias rows gated out. It corrects $\hat G$ and, through the Friedland trim, $\hat m_\xi$, by $\hat m_\xi\leftarrow 0.995\,\hat m_\xi+0.05\,r/\Delta t_b$ for $\|r_{xy}\|<\SI{0.5}{\meter}$, clamped to $\pm 0.1$ and active in the converged regime only.

\subsection{The Delayed-Fusion Rule}

\label{sec:transport}

A packet carries $\{\hat G_j,\hat s_j,P_j,t_j\}$: the sender's own load-pose estimate, not its vessel pose. The receiver fast-forwards it by its own current load-twist estimate,
\begin{equation}
\label{eq:composite}
T=\hat G_j(t-\tau)\,\Exp\bigl(\tau\,\hat\xi_{\text{self}}\bigr),\qquad \hat\xi_{\text{self}}=\Ad_{m(\hat s_{\text{self}})}\zeta_{\text{self}},
\end{equation}

reconstructed from its own odometry through its own cable constraint. As executed, the rule applies $\Ad_{m(\hat s_{\text{self}})}$ to the \emph{raw} odometry sample $\zeta_{\text{self}}$ rather than to the bias-corrected $\hat\zeta_{\text{self}}$ that propagation~\eqref{eq:slaved} uses.

The geometric content of~\eqref{eq:composite} is $\Ad_{m(\hat s_{\text{self}})}$: the map by which the taut-cable constraint converts a vessel-frame odometry sample into a load-frame twist. It is the receiver's own slaved-twist model; the same map~\eqref{eq:slaved} applies at $\SI{50}{\hertz}$, and it is what the ablation of Section~\ref{sec:res_ablation} removes. Both $T$ and $\hat G$ are load-pose estimates in one common frame, so the data flow comprises no restriction map, and the transmitted shape $\hat s_j$ enters no reported run; the maps $\Ad_{\tilde m_j}$ of Definition~\ref{def:sheaf} organize the error coordinates in which Section~\ref{sec:gauge} states the gauge.

The applied correction is $\hat G\leftarrow\hat G\Exp\bigl(\alpha\Log(\hat G^{-1}T)\bigr)$ with fixed gain $\alpha=\kappa_g\Delta_c$, where $\Delta_c$ is the send epoch and $\kappa_g=2.0$ throughout. With $\Delta_c=\SI{0.05}{\second}$ on the reduced plant and $\SI{0.1}{\second}$ on the multibody plant, the executed gains are $\alpha=0.1$ and $0.2$, a configuration difference between the plants that Section~\ref{sec:res_floor} carries explicitly into the cross-plant comparison. All reported runs use unit edge weights ($w_e\equiv 1$).

The estimator evaluated in this paper is the common-attachment specialization $a_j\equiv0$ of Lemma~\ref{lem:triv}: propagation and transport both ride $\Ad_{m(\hat s)}$ alone. This is a scope decision, and it is not free, because the multibody plant attaches at the caisson vertices with moment arms from $\SI{3.24}{\meter}$ to $\SI{4.00}{\meter}$. Two things follow, and both are reported. The specialization leaves a plant--filter attachment offset that is an unmodeled disturbance in every number below; and it is a \emph{compensating} truncation, in that it cancels part of the error the disabled $\zeta_{\text{rel}}$ would otherwise contribute, which is why restoring the attachment term without also restoring the shape rate makes the filter worse rather than better.

This paper therefore validates the specialization. It is exact when the cables are co-located, $a_j\equiv0$; when they are not, \eqref{eq:phigs} shows the attachment term enters proportionally to the yaw rate, so the model error is gated by the maneuver and vanishes on a straight tow, whatever the moment arm. Section~\ref{sec:res_floor} measures that gating on the deployment plant with the levered arm that restores $\Ad_{T(a)}$ in both places, alongside a propagation-only lever and a complete-model arm that also enables $\zeta_{\text{rel}}$; all three are diagnostics, and none supplies a production result. Validating the general-offset estimator needs the state augmentation Proposition~\ref{prop:zetarel} specifies and is outside this paper's scope.

\subsection{Covariance Architecture, Algorithm, and Cost}
\label{sec:covariance}

Propagation and the local direction and fiducial updates are invariant-EKF steps. Inter-agent fusion is permutation-invariant by construction: each tick's neighbor packets are consumed at one base point, the receiver forms every residual against the pre-fusion pose, sums them, and applies the correction once. The inter-agent mean fusion is fixed-gain geometric, and the inter-agent covariance fusion is a covariance-intersection-inspired heuristic that carries no consistency guarantee: because the mean update is fixed-gain by~\eqref{eq:composite} while the covariance weight is chosen by a separate grid search, the standard conservativeness guarantee~\cite{julier1997nondivergent} does not transfer, even on the pose block.

The covariance is fused by a covariance-intersection combination on the pose block, followed by a cross-block decorrelation that zeroes the pose-to-auxiliary blocks; every measurement update is Joseph-form. Two properties matter for reading the results, and neither is hidden: with several neighbors, the pose blocks are combined pairwise in consumption order, so the covariance path is \emph{not} permutation-invariant even though the batched mean is, and cross-neighbor correlations are not modeled at all. Appendix~\ref{app:config} gives the $\omega$-grid, the age inflation, and the decorrelation step. The staleness results of Section~\ref{sec:results} are a property of the transport rather than of this calibration: freezing the fusion covariance, replacing the intersection with a naive average, and imposing a covariance floor each leave the median floor and the fitted coefficients bit-identical.

Because the guarantee does not transfer, we measure the realized calibration of the production configuration rather than assert it; Section~\ref{sec:res_impl} reports it.

Algorithm~\ref{alg:diekf} lists one agent's step. It touches a nine-dimensional error state and a fixed number of $\SEof$ compositions, so the per-event cost is $O(1)$ in fleet size and the per-agent cost is $O(d_j)$ in degree. Each packet as transmitted carries $96$ bytes (pose $3$, shape $2$, pose-block covariance $6$, timestamp $1$, all double precision), to which the correction of Section~\ref{sec:endpoint} adds the sender's three-component twist for $120$ in total; a buffered-rollback handler needs the same fields. The shape field is transmitted but read by no reported run, so a minimal implementation of the executed rule needs $80$ bytes and the corrected rule $104$. ``Three floats'' throughout means three double-precision values at this width. The quantity a deployment cares about is the estimator's own cost, not the simulator's. On a single contemporary CPU core, an unoptimized implementation takes $\SI{141}{\micro\second}$ per propagation step, $\SI{13}{\micro\second}$ per direction update and $\SI{51}{\micro\second}$ per batched fusion event with one neighbour; amortized over a $\SI{50}{\hertz}$ tick with the $\SI{20}{\hertz}$ direction channel and $\SI{10}{\hertz}$ fusion that is $\SI{156}{\micro\second}$ against a $\SI{20}{\milli\second}$ budget, a duty of $0.78\%$, with a worst-case tick of $\SI{205}{\micro\second}$ when all three coincide. The multibody \emph{simulation} runs $2.8\times$ slower than real time, but that figure is dominated by the plant and says nothing about the estimator.

\begin{algorithm}[!t]
\caption{DIEKF-$\Sigma$: one agent step}
\label{alg:diekf}
\begin{algorithmic}[1]
\Require odometry $\zeta$, cable-direction sample, neighbor packets $\{(\hat G^{\text{stale}}_j,\hat s_j,P_j,\tau_j)\}$, optional fiducial $Z$ \Statex \textit{Configuration:} steps are listed in application order, packet consumption first (batched at one base point, so the update is permutation-invariant across neighbors); bias states carry priors but are not updated ($\hat\beta,\hat b_g$ frozen at their prior draw); the fusion transport is built from the raw odometry sample $\zeta$, not the bias-corrected $\hat\zeta$ that propagation uses; $a\equiv0$ in the filter, so both rides reduce to $\Ad_{m(\hat s)}$ while the plant keeps its true offsets; $\zeta_{\text{rel}}$ off per Proposition~\ref{prop:zetarel}; $w_e\equiv 1$; $\Phi_{Gs}$ per~\eqref{eq:phigs}; the transmitted shape $\hat s_j$ unused in every reported run. \State $G_0\leftarrow\hat G$ 

\Comment{one base point for the whole tick}
\For{all neighbor packets $j$}
  \State $T_j\leftarrow\hat G^{\text{stale}}_j\Exp(\tau_j\Ad_{m(\hat s)}\zeta)$ \Comment{receiver's own load twist, $a\equiv0$}
  \State $r_j\leftarrow\Log(G_0^{-1}T_j)$ \Comment{every residual at $G_0$}
\EndFor
\State $\hat G\leftarrow G_0\Exp\bigl(\alpha\sum_j w_e r_j\bigr)$; batched CI $+$ decorrelation on $P$
\State $\hat\zeta\leftarrow(\zeta_x(1-\hat\beta),\ \zeta_y,\ \zeta_\omega-\hat b_g)$
\State $\hat\sigma\leftarrow\hat\sigma_i+\hat\theta_a-\mathrm{yaw}(\hat G)$ \Comment{same-instant identity}
\State $\hat\xi\leftarrow\Ad_{m(\hat s)}\hat\zeta+\hat m_\xi$;\ \
       $\hat G\leftarrow\hat G\Exp(\Delta t\,\hat\xi)$;\ \
       $P\leftarrow\Phi P\Phi^\top+Q$
\If{cable-direction sample available}
  \State scalar Joseph update on $\hat\sigma_i$
\EndIf
\If{fiducial $Z$ available (anchored agent)}
  \State $r\leftarrow\Log(\hat G^{-1}Z)$; full Joseph update; update trim $\hat m_\xi$
\EndIf
\State \Return $\hat G,\hat s,P$
\end{algorithmic}
\end{algorithm}

\section{The Order of the Staleness Cost}
\label{sec:analysis}

The residual of~\eqref{eq:composite} is nonzero at $\tau=0$ because the sender and receiver are independently drifting filters. We define $E_{ij}(t)=\hat G_i(t)^{-1}\hat G_j(t)$ as the receiver–sender pose disagreement at the fusion instant and $\delta_{ij}(t)=\Log E_{ij}(t)\in\seof$ as its coordinates. The same quantity~\eqref{eq:disagreement} averages over pairs. Since $T(0)=\hat G_j(t)$ by~\eqref{eq:composite}, $r_{ij}(0)=\delta_{ij}(t)$ holds identically. The residual is therefore based at the current inter-agent disagreement.
\begin{proposition}[Exact endpoint identity]
\label{prop:identity}
Consider a shared edge under the executed composite~\eqref{eq:composite} and let $r_{ij}(\tau)=\Log(\hat G_i^{-1}T)$ be the fusion residual against the receiver’s estimate. Define the sender’s \emph{endpoint increment} and \emph{effective generator} over the window,
\begin{equation}
\label{eq:omega}
\Omega_j(t,\tau):=\Log\bigl(\hat G_j(t-\tau)^{-1}\hat G_j(t)\bigr), \qquad \bar\xi_j:=\Omega_j/\tau .
\end{equation}
Then, wherever the selected logarithm branch is valid,
\begin{equation}
\label{eq:exact_identity}
\hat G_i^{-1}T=\Exp\bigl(\delta_{ij}(t)\bigr),\Exp\bigl(-\Omega_j\bigr),
\Exp\bigl(\tau\hat\xi_{\text{self}}\bigr)
\end{equation}
This identity holds without any smoothness assumption, propagation model, or constraint on the sender's behavior inside the window.
\end{proposition}

Equation~\eqref{eq:exact_identity} is exact but not informative, as $\bar\xi_j$ is determined solely by the sender's endpoints. Extracting an order requires a hypothesis on the increment size. The next result rests on this hypothesis, not on the identity itself.

\begin{proposition}[Local first-order expansion in the effective mismatch]
\label{prop:exact}
Assume \emph{(i)} $\delta_{ij}(t)$ remains in a compact subset of the injectivity domain of $\Log$, bounded away from the rotation branch cut, where $J_r^{-1}$ and the remainder constants are uniformly conditioned; and \emph{(ii)} the \emph{small-endpoint-increment} condition
\begin{equation}
\label{eq:small_increment}
|\Omega_j(t,\tau)|+\tau|\hat\xi_{\text{self}}(t)|=O(\tau).
\end{equation}
Writing the \emph{effective endpoint mismatch}
$A^{\text{eff}}{ij}:=\hat\xi{\text{self}}(t)-\bar\xi_j(t,\tau)$,
\begin{equation}
\label{eq:mismatch_general}
r_{ij}(\tau)=\delta_{ij}(t)+\tau,J_r^{-1}\bigl(\delta_{ij}(t)\bigr)
\bigl[A^{\text{eff}}_{ij}\bigr]+O(\tau^2),
\end{equation}
$J_r^{-1}(X)$ denotes the right-Jacobian factor of $\SEof$ at $X$, defined by $\Log(\Exp(X)\Exp(Y))=X+J_r^{-1}(X)Y+O(|Y|^2)$~\cite{sola2018micro}, with $J_r^{-1}(0)=I$. Condition~\eqref{eq:small_increment} holds under bounded piecewise-continuous propagation. It fails if a finite pose reset occurs inside the window, in which case $\Omega_j=O(1)$ and $\bar\xi_j=O(1/\tau)$.
\end{proposition}

\begin{corollary}[Smooth-propagation reading]
\label{cor:smooth}
If the sender propagates smoothly across the window and no pose reset occurs, then $\bar\xi_j=\hat\xi_j(t)-\tfrac{\tau}{2}\dot{\hat\xi}_j(t)+O(\tau^2)$, and hence
\begin{equation}
\label{eq:mismatch_orders}
A^{\text{eff}}{ij}=\varepsilon_{ij}+\tfrac{\tau}{2}\dot{\hat\xi}j+O(\tau^2),
\qquad
\varepsilon{ij}:=\hat\xi_{\text{self}}(t)-\hat\xi_j(t),
\end{equation}
This is the same-instant reconstruction disagreement. Only under this hypothesis does the first-order term of~\eqref{eq:mismatch_general} separate into a $\tau$-independent estimate-level offset and a smooth-motion quadrature term. At $\delta_{ij}=0$, the residual is $\tau\varepsilon_{ij}+\tfrac{\tau^2}{2}(\dot{\hat\xi}_j+[\varepsilon_{ij},\hat\xi_j])+O(\tau^3)$.
\end{corollary}

The two hypotheses are distinct, and the estimator's update channels violate them in different ways. Condition~\eqref{eq:small_increment} requires only that the total pose increment be small and is preserved under bounded piecewise-continuous propagation. Corollary~\ref{cor:smooth} additionally forbids a pose reset. The fusion and fiducial channels update the pose and can violate the first condition. The direction channel updates only the shape state and covariance, leaving the pose continuous, and can violate only the second. An identity update that also writes the pose is present in the implementation but is disabled with $\zeta_{\text{rel}}$ in every reported run; see Section~\ref{sec:filter_core}.

\begin{remark}[Design point]
\label{rem:designpoint}
The residual vanishes identically at every lag if the following hold: (i) the estimates coincide when the window opens, $\hat G_i(t-\tau)=\hat G_j(t-\tau)$; (ii) sender and receiver hold mutually consistent frozen shape estimates; (iii) their reconstructed load twists agree and are constant across the window; (iv) the separated drift trim is inactive at both ends; and (v) neither agent applies a pose-writing correction inside the window. Hypothesis (iv) is essential. Propagation adds $\hat m_\xi$ to the reconstructed twist, while~\eqref{eq:composite} does not. Under (i)–(iii) with $\hat m_\xi\neq0$, the residual is $|r_{ij}|=\tau|\hat m_\xi|+O(\tau^2)$.
\end{remark}

Two consequences of~\eqref{eq:mismatch_orders} govern the remainder. The residual is linear in lag when estimate-level disagreement dominates and quadratic when smooth motion dominates. Shape motion alone cannot produce a first-order channel. Section~\ref{sec:res_endpoint} analyzes the offset-free limit on the plant where (iv) holds and reports the surviving term where it does not.

The no-jump hypothesis restricts the domain of validity for these expansions. A lag of $\SI{1.6}{\second}$ spans sixteen send epochs on the multibody plant and thirty-two on the reduced plant. The direction channel fires more frequently, so at large lags many corrections occur inside the window and $\tau\bar\xi_j$ may not be small. The expansion models the short-lag regime. Long-lag measurements are phenomenologically consistent with the expansion but do not test it. Section~\ref{sec:res_edge} measures the residual directly, edge by edge, where the hypothesis holds.

\begin{remark}[The fusion step in isolation]
\label{rem:stabscope}
Linearized about consensus at $\tau=0$, the batched fusion step is $x^{+}=(I-\kappa_g\Delta_c(L_{\mathcal{G}}\otimes I_3))x+u$. This step is order-independent because every residual is formed at a single base point. Contraction on the gauge complement occurs exactly when $\kappa_g\Delta_c\lambda_{\max}(L_{\mathcal{G}})<2$. The deployed values $\kappa_g=2.0$, $\Delta_c=\SI{0.1}{\second}$ on $C_5$ yield $0.72$. This property holds for one factor of the cycle at zero lag and does not certify the executed estimator, which operates at finite lag inside a hybrid loop with non-isometric propagation and bias states drifting as a random walk. We claim no stability or stationarity result. Every disagreement reported below is a finite-horizon measurement.
\end{remark}

\subsection{Residual Terms and Their Orders}
\label{sec:taxonomy}

The residual decomposition contains four quantities with distinct roles in the packet lag: the state-level transport residual, which carries both orders; the cross term, first order; the transport energy, second; and the closed-loop excess, their sum, which has no order of its own. Appendix~\ref{app:config} tabulates them.

The last row is not a third order but a mixture, which determines how the terminal-window disagreement must be decomposed. The disagreement functional~\eqref{eq:disagreement} is squared. In local coordinates, the pairwise log-error at lag $\tau$ is $e_\tau=e_0+\Delta_\tau$, where $e_0$ is the baseline noise-and-implementation error and $\Delta_\tau=O(\tau)$ is the latency-induced increment of Proposition~\ref{prop:exact}.
\begin{equation}
\label{eq:crossterm}
D(\tau)-D_{\rm same}(0)=\underbrace{2,\mathbb{E}[\langle e_0,\Delta_\tau\rangle]}{C(\tau)}
+\underbrace{\mathbb{E}\bigl[|\Delta\tau|^2\bigr]}_{Q(\tau)},
\end{equation}
The first term is $O(\tau)$ when the baseline and latency-induced errors are correlated. The second term is $O(\tau^2)$.

Two consequences of~\eqref{eq:crossterm} are properties of the decomposition, not of any particular fit. First, the model-correct statistic for the presence of a first-order channel is the linear coefficient of $C$. A nonzero linear coefficient is forbidden by an $O(\tau^2)$ excess, so identifying the two terms requires resolving that coefficient away from zero. Second, $e_0$ and $e_\tau$ in~\eqref{eq:crossterm} are the same realization of the same maneuver, differing only in lag. A reference run on a different maneuver, such as a straight-tow control, does not satisfy this condition, since its $e_0$ is a different random variable and the difference confounds the latency increment with the change in excitation. The admissible reference is the same formation and seed at zero lag on the same noise stream. Section~\ref{sec:res_floor} identifies $C$ and $Q$ under that pairing.

Throughout, closed-loop refers to the controlled plant and not to feedback from the estimate. The closed-loop terminal-window disagreement is the terminal-window inter-agent inconsistency of an estimator running alongside a controlled transit. The value reached by a better transport rule, whether $C$ or $Q$, is determined by~\eqref{eq:mismatch_orders}.

\subsection{An Endpoint-Corrected Transport}
\label{sec:endpoint}

The quadratic term of~\eqref{eq:mismatch_orders} is a removable quadrature error. The linear term is determined by an estimate-level disagreement concealed by the lag and is not accessible to quadrature. Removing the quadratic term requires one additional field in the packet.

\begin{proposition}[Endpoint-corrected transport]
\label{prop:endpoint}
Let the sender transmit its reconstructed load twist $\hat\xi_j(t-\tau)$ alongside its pose, and let the receiver fast-forward by the endpoint average
\begin{equation}
\label{eq:endpoint}
T^{\text{ep}}=\hat G_j(t-\tau),
\Exp\Bigl(\tfrac{\tau}{2}\bigl(\hat\xi_j(t-\tau)+\hat\xi_{\text{self}}(t)\bigr)\Bigr).
\end{equation}
Both twists are load-frame objects, so the average is taken in a single tangent space. Under smooth motion with exact, mutually consistent twists, the deterministic residual of~\eqref{eq:endpoint} against the time-ordered flow is $O(\tau^3)$, compared to $O(\tau^2)$ for the constant-twist rule~\eqref{eq:composite}. The estimate-level term of~\eqref{eq:mismatch_orders} is not removed, but its coefficient is halved.
\begin{equation}
\label{eq:ep_orders}
r^{\text{ep}}_{ij}(\tau)=\frac{\tau}{2}\varepsilon-\frac{\tau^2}{4}[\bar\xi,\varepsilon]+O(\tau^3).
\end{equation}
\end{proposition}

The halving is sharper than an order statement. It fixes two independently measurable numbers in advance and leaves nothing to fit.
\begin{remark}[Two predictions from one cause]
\label{rem:halving}
Write the latency-induced increment as $\Delta_\tau=\tau a+\tau^2 b$. The cross term of~\eqref{eq:crossterm} has leading coefficient $c_1=2,\mathbb{E}[\langle e_0,a\rangle]$ and the transport energy has $q_2=\mathbb{E}[|a|^2]$, both governed by the first-order channel $a$, the quadrature term $b$ entering the energy only at $O(\tau^3)$. Under the \emph{halving hypothesis}—that the closed-loop channel $a$ inherits the residual’s first-order coefficient up to a lag-independent factor, so that halving the latter halves the former—the two coefficients are then predicted to move as $c_1\to c_1/2$ and $q_2\to q_2/4$, with no free parameter. The hypothesis is what converts Proposition~\ref{prop:endpoint}, a statement about one edge’s residual, into a statement about the measured floor; it is not implied by that proposition, and Section~\ref{sec:res_endpoint} tests both predictions and the ratio between them.
\end{remark}

Section~\ref{sec:res_endpoint} measures both coefficients and reports where the prediction holds and where its sharper self-consistency form fails. The correction is deployable at the cost recorded in Section~\ref{sec:covariance}: three doubles per packet, no fused-quantity read, and per-event cost unchanged.

\subsection{The Same-Instant Reconstruction Boundary}
\label{sec:zetarel}

Algorithm~\ref{alg:diekf} recomputes $\hat\sigma$ at every step from the same $\hat G$ that the next line's $\hat\xi$ then propagates. Any route to $\zeta_{\text{rel}}$ through the same-instant identity closes a loop through the filter's own state. The following proposition identifies which part of that loop is genuine kinematics and which part the sensor suite cannot supply.

\begin{proposition}[The same-instant identity does not supply the load angular rate]
\label{prop:zetarel}
For $m(\sigma,\sigma_i)=(R(\sigma-\sigma_i),,l(\cos\sigma,\sin\sigma))$,
\begin{equation}
\label{eq:zetarel_closed}
\zeta_{\text{rel}}=(m^{-1}\dot m)^\vee=\Bigl(l,\dot\sigma,(-\sin\sigma_i,\cos\sigma_i),\ \ \dot\sigma-\dot\sigma_i\Bigr).
\end{equation}
Writing $\hat\phi=\hat\sigma-\hat\sigma_i$, the same-instant identity of Section~\ref{sec:filter_core} gives $\hat\phi=\hat\theta_a-\mathrm{yaw}(\hat G)$ exactly, so $\dot{\hat\phi}=\hat\zeta_\omega-\hat\xi_\eta$. Both channels of~\eqref{eq:zetarel_closed} therefore require $\dot{\hat\sigma}$, and $\zeta_{\text{rel},\eta}=\hat\zeta_\omega-\hat\xi_\eta$ is not an independent read on $\hat\xi_\eta$: substituted into the $\eta$-row of~\eqref{eq:slaved} it returns $\hat\xi_\eta=\hat\xi_\eta$ for every value. The shape state and the same-instant identity alone cannot supply the load’s own angular rate.
\end{proposition}

Proposition~\ref{prop:zetarel} specifies the scope of the algebraic update used by the present filter. It proves that the same-instant identity alone cannot determine $\hat\xi_\eta$. This does not preclude estimating that rate from measurement histories, dynamics, or additional excitation. The observability test of Section~\ref{sec:res_pinning} leaves $(\delta\sigma,\delta\eta)$ unreachable when the correction is disabled and recovers $\delta\eta$ when the correction dynamics are enabled. The divergence of the complete-model diagnostic in Section~\ref{sec:res_endpoint} establishes an instability of that implementation, not a sensor-suite impossibility.

\section{Experimental Design}
\label{sec:experimental_design}

\subsection{Questions, Plants and Arms}
\label{sec:questions}

The campaign answers three questions. \textbf{Q1:} does the executed single-edge residual follow the local predictor of Proposition~\ref{prop:exact}? \textbf{Q2:} Does a corresponding first-order channel appear in the closed-loop disagreement? \textbf{Q3:} How much does the endpoint transport recover against the constant-twist rule and a delay-aware alternative?

\label{sec:plants}
DIEKF-$\Sigma$ is evaluated on two numerically independent plants sharing the estimator, the metric, the window rules, and the fit code verbatim, so agreement between them is a statement about the algorithm, and disagreement localizes to the plant. The reduced plant integrates the constrained shape dynamics directly by fourth-order Runge–Kutta at $\Delta t=\SI{0.01}{\second}$ with a load step taken exactly on $\SEof$. The multibody plant is a Drake~1.51.1 simulation with SAP contact at $h=\SI{1}{\milli\second}$: a $\SI{2500}{\kilogram}$ pentagon caisson towed by $N\in{4,5}$ vessels on $\SI{12}{\meter}$ distance-constraint cables with analytic tension recovery, under linear drag and a fan-holding controller. The plants, integrators, constraint solvers, and shape evolution are independent; the estimator is not reimplemented between them. They are \emph{not} independent in the sensing premise, which Section~\ref{sec:limitations} takes up. Table~\ref{tab:plantmodel} fixes the constants a reader needs and Appendix~\ref{app:config} the rest.

Sensing is identical on both: odometry at $\SI{50}{\hertz}$ with surge noise $\sigma=0.01+0.02|v|$, sway $\SI{0.01}{\meter\per\second}$ and gyro $0.2^\circ\mathrm{s}^{-1}$ under a bias random walk; the cable-direction channel at $\SI{20}{\hertz}$ with $\kappa_{\text{dir}}=1/(1^\circ)^2=3.28\times10^{3},\mathrm{rad}^{-2}$; and the dock fiducial at $\SI{5}{\hertz}$ at one agent. Agents communicate over a $C_N$ cycle, emitting simultaneously at a send epoch of $\SI{0.05}{\second}$ on the reduced plant and $\SI{0.1}{\second}$ on the multibody plant, with fusion gain $\kappa_g=2.0$ and persistent turn $\eta(t)=0.15+0.10\sin(0.05t)$. All agents enter denial with known transformations from their odometric frames to the shared operational frame, so the campaigns test state uncertainty and not unknown inter-frame registration.

\subsection{Baselines and Ablations}
\label{sec:baselines}

Four comparison arms share the experimental design. \textbf{B0}, dead reckoning, fuses nothing. \textbf{B1} is our own architecture with zero latency on the complete graph: it is the strongest reference we measure, and a zero-latency \emph{decentralized} bound rather than a centralized filter, as labeled throughout. \textbf{B2} sets the transport to zero while retaining the full covariance-intersection path with age inflation $\tau^2Q_\tau$, making it the CI-only arm: the covariance path of~\cite{julier1997nondivergent} retained in full with the transport removed. Like the production rule, it inherits no consistency guarantee, because its mean update is fixed-gain.

A fourth arm, \textbf{P2}, is the delay-aware comparator. Where the paper rule fast-forwards the sender’s stale pose, P2 rolls the receiver back to the packet’s timestamp along an odometry-only shadow, forms the correction at the matched time, and applies it forward:
$G_{\text{sh}}=\hat G\Exp(-\tau\hat\xi_{\text{self}})$,
$\delta=\Log(G_{\text{sh}}^{-1}\hat G_j(t-\tau))$,
$\hat G\leftarrow\hat G\Exp(\alpha w_e\delta)$. The shadow is odometry-only by construction, so no fused quantity re-enters the rollback path—the feedback that made a naive rollback diverge in our trials. P2 consumes exactly the packet contents the paper rule consumes, which makes the comparison one of architecture rather than information.

The ablation \textbf{A2} replaces the receiver’s constraint-reconstructed load twist $\Ad_{m(\hat s)}\hat\zeta$ by the raw vessel-frame twist $\hat\zeta$ \emph{in the packet transport}~\eqref{eq:composite} only. Propagation~\eqref{eq:slaved} is untouched, so A2 ablates the reconstruction where the lag acts and nowhere else, and it ablates no inter-agent map (Section~\ref{sec:transport}). Its per-fusion transport error is $(\Ad_m-I)\hat\zeta$, whose rotation component is identically zero and whose translation component is $(R-I)\hat v+l,\hat\omega,u$ with $u$ a unit vector.

All arms use matched formation draws and share the staleness grid, estimator, metric, and fit protocol, so tuning budgets are matched by construction rather than by effort. Section~\ref{sec:res_baselines} reports B0, B1 and B2, Section~\ref{sec:res_endpoint} the P2 comparator, and Section~\ref{sec:res_ablation} the A2 ablation. Two comparators a reader will want are absent, and no arm here substitutes for them: a delayed centralized invariant filter and a fixed-lag smoother. P2 is architecture-matched, so it bounds what buffering recovers \emph{within} this design and ranks nothing outside it.

Statistical strength on the reduced plant is counted in replicates per (arm, $\tau$) point, a replicate being a (formation, seed) pair: the primary floor sweep contributes $120$ per point, each control and diagnostic arm $36$, and the paired decomposition $24$. On the multibody plant, the floor sweep contributes $48$ replicates per (arm, $\tau$) point against $24$ for its straight-tow control, the paired decomposition $24$ seeds, and the dock scorecard $50$ transits per arm.

\subsection{Metrics, Protocol, and Statistical Treatment}
\label{sec:metrics}

The primary inconsistency metric is the disagreement functional~\eqref{eq:disagreement}, evaluated over the last $30\%$ of each run. Correctness is reported separately, through pre-anchor gauge drift against ground truth and the anchored average normalized estimation error squared, every value of which carries its measurement horizon.

Noise floors are measured rather than fitted: $D_0$ is a per-$\tau$ matched straight-tow control cell rather than a single pinned constant—the control is itself $\tau$-dependent—and cross-plant agreement is assessed by equivalence tests on the exponent difference (band $[-0.2,+0.2]$) and the coefficient ratio (band $[1/1.3,1.3]$), evaluated on the pre-specified six-lag grid. We exclude solver artifacts using a noise-power invariance test across the integrator-step grid, run on both plants. Both plants hold the cable constraint by construction, so unilateral cables are outside the premise of Assumption~\ref{ass:regime} entirely.

Intervals are $95\%$ bootstrap, $20,000$ draws, multiplicity-weighted over replicates, with the resampling unit being the (formation, seed) replicate on the reduced plant and the seed on the multibody plant. They are per-comparison and unadjusted.

The controller consumes odometry and cable direction only, never the load-pose estimate: running one seed with the fusion rule set to the paper rule, to dead reckoning, or to consensus yields a bit-identical plant trajectory to machine precision, while the estimates diverge by up to $\SI{11.0}{\meter}$ on the calibration transit and $\SI{226}{\meter}$ on the dogleg transit. All reported accuracy numbers therefore state how well the fleet knows the load pose rather than how well it is steered.

\begin{table}[!t]
\centering
\caption{Configuration a reader needs to interpret the results. Appendix~\ref{app:config} carries the full plant, controller, schedule and communication constants.}
\label{tab:plantmodel}
\footnotesize
\renewcommand{\arraystretch}{1.15}
\begin{tabularx}{\columnwidth}{@{}lX@{}}
\toprule
simulator & Drake 1.51.1, SAP, $h=\SI{1}{\milli\second}$\\
load & pentagon caisson, $\SI{2500}{\kilogram}$, circumradius $\SI{4}{\meter}$\\
vessels & $N\in\{4,5\}$, cables $\SI{12}{\meter}$, distance constraint with analytic tension\\
maneuver & $\dot\theta_{\text{ref}}=\bar\eta+A_\eta\sin(0.05t)$; $(\bar\eta,A_\eta)=(0.15,0.10)$ maneuvering, $(0.03,0.02)$ floor sweep, $(0,0)$ straight-tow controls [rad\,s$^{-1}$]\\
odometry & \SI{50}{\hertz}; surge $\sigma=0.01+0.02|v|$, sway $\SI{0.01}{\meter\per\second}$, gyro $0.2^\circ\mathrm{s}^{-1}$ under a bias random walk\\
direction & \SI{20}{\hertz}, von Mises $\kappa_{\text{dir}}=1/(1^\circ)^2$\\
dock fiducial & \SI{5}{\hertz}, one agent; full $\SEof$ fix, $R_b=\mathrm{diag}(0.05^2,0.05^2,(0.5^\circ)^2)$\\
comms & $C_N$ cycle; send epoch \SI{0.1}{\second}; $\tau$ an exact multiple of $T_c=\SI{10}{\milli\second}$. A lag shorter than the send epoch is well defined because $\tau$ is the age of a consumed packet's contents, not a packet rate: it is set by the delay line, so $\tau=\SI{0.05}{\second}$ on a $\SI{0.1}{\second}$ epoch means each arriving packet is $\SI{0.05}{\second}$ old; drop and jitter arms configured but not reported\\
\bottomrule
\end{tabularx}
\end{table}

\section{Results}
\label{sec:results}

Results are reported by claim, against the objectives of Problem~\ref{prob:main}. Every quantity below is a finite-horizon summary over the declared evaluation window and lag grid; none is a statement about a limit.

\subsection{One Anchor Pins the Fleet}
\label{sec:res_pinning}

The gauge is computable before any simulation: assembling $\LF^L$ yields exactly three machine-zero eigenvalues, the $\ker\LF^L\cong\seof$ of Theorem~\ref{thm:gauge} annihilated to $1.3\times10^{-15}$, and one full-rank anchor lifts all three, with $\lambda_{\min}$ scaling in anchor strength ($0.175$ at unit, $0.021$ at $0.1$, $0.380$ at $10$). Structurally and shape-only, the computation is plant-independent.

The same object appears inside the implemented filter: a Gramian rank test on the executed nine-state error vector returns the gauge of~\eqref{eq:kernel} within its kernel, leaving $(\delta\sigma,\delta\eta)$ unobservable at every agent, $\delta\sigma$ because $\hat\sigma$ is reconstructed rather than propagated and $\delta\eta$ because the production transition disables the shape-motion correction, which enabling those dynamics reverses. Appendix~\ref{app:config} gives the ranks; this characterizes the executed estimator, not a sensor-suite impossibility.

\begin{figure*}[!t]
\centering
\includegraphics[width=\columnwidth]{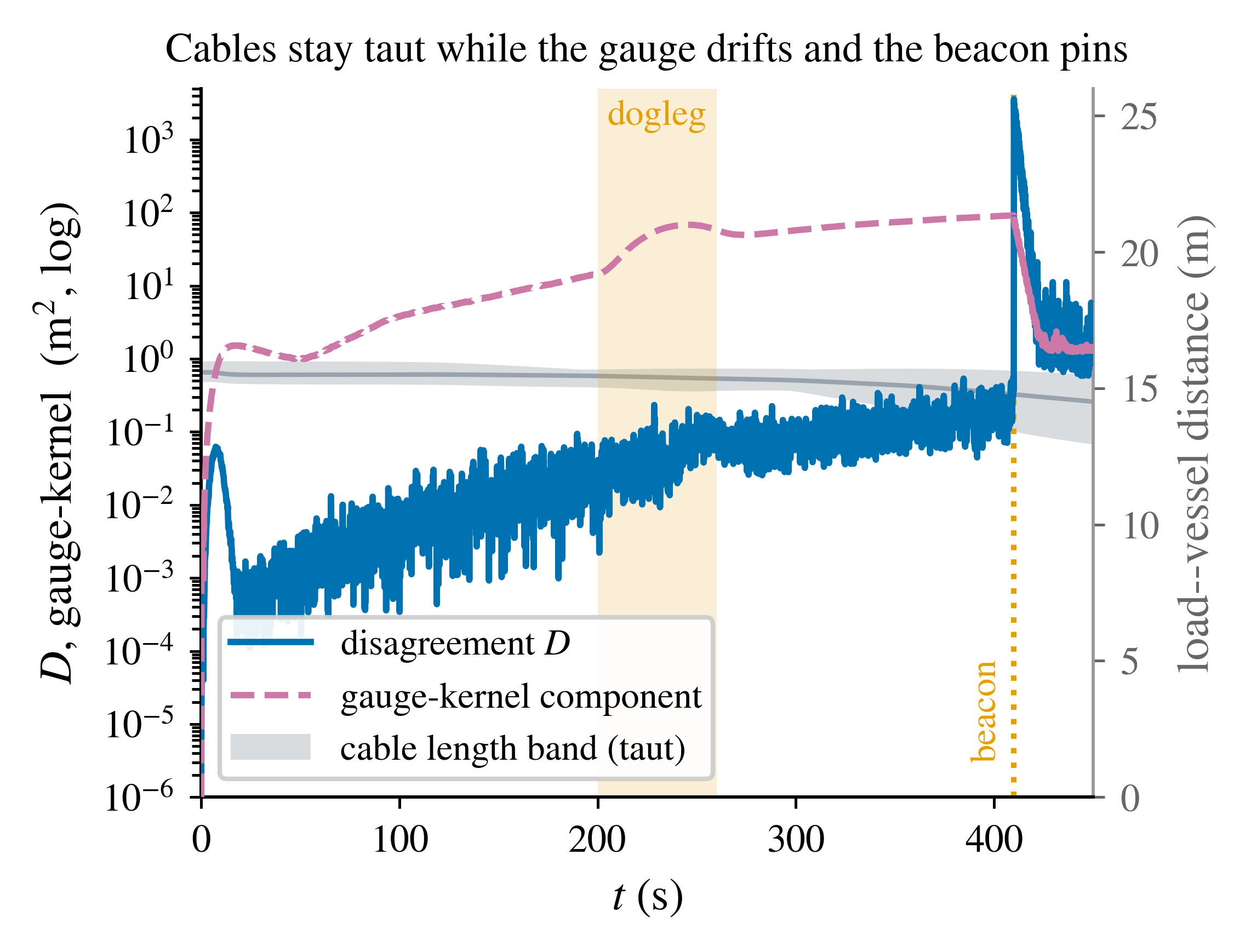}
\includegraphics[width=0.9\columnwidth]{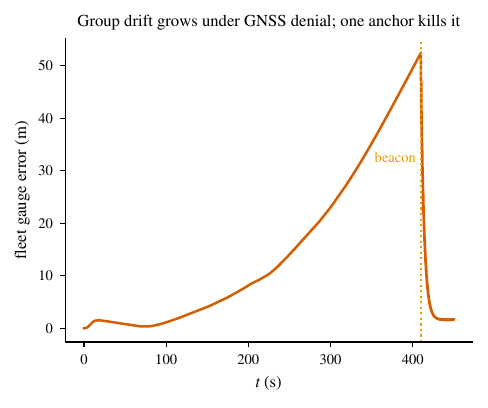}
\caption{The gauge during a controlled transit. \emph{(a)} One transit, shared logarithmic time axis: the maneuver excites $D(t)$; its gauge-kernel component grows through the denial interval, and only the beacon removes it, the acquisition spike being the anchored agent snapping to truth against the still-drifting fleet. Load--vessel distances stay in the constraint band throughout, but distance alone does not establish tension, so clause~(T) is checked from the recovered cable force in Section~\ref{sec:res_impl}. \emph{(b)} Fleet gauge error: mean estimate against truth over the $\SI{400}{\second}$ dogleg transit; tens of meters, removed by the single dock anchor. Table~\ref{tab:baselines}'s pre-anchor drift is a different $\SI{130}{\second}$ cell, not comparable.}
\label{fig:heroD}
\end{figure*}

The controlled transit realizes this. Through $\SI{400}{\second}$ of GNSS denial, the five per-agent estimates drift as one rigid gauge orbit: the kernel-projected error grew while its $\LF^L$-orthogonal complement stayed two orders of magnitude smaller, leaving truth by tens of meters while staying mutually consistent (Fig.~\ref{fig:heroD}). One $\SI{5}{\hertz}$ anchor on $C_5$ then removes it at a measured network diffusion rate: fitting the post-anchor relaxation of the kernel-projected fleet error gives $\tau_{\text{net}}\approx\SI{4.0}{\second}$ across three dock transits and $\SI{3.6}{\second}$ across eight calibration transits. With three transits, we report the values rather than a bootstrap interval.

This confirms Corollary~\ref{cor:pin} structurally: one absolute channel at one vessel removes the fleet-wide gauge through fusion alone. It asserts only that a full-rank vertex potential removes the frozen operator's kernel and predicts no rate, so the executed sampled estimator's recovery times stay a separate claim. The topology sweep of Appendix~\ref{app:config} is not decisive either: within the tested configurations higher algebraic connectivity gave no measurable improvement in the fitted anchor-propagation rate, the limiting factor among anchor sampling, gain saturation, covariance evolution, the nonlinear updates and the fit window is not identified, and it varies the unpinned $\lambda_2$ rather than the $\lambda_{\min}(\LF^L+V_{\text{anchor}})$ the corollary names.

\subsection{The Terminal-Window Disagreement and Its Two Terms}
\label{sec:res_floor}

By Corollary~\ref{cor:smooth} the residual splits into a $\tau$-independent estimate-level term and a smooth-motion term, so the terminal-window excess $\Dss(\tau)-\Dss(0)$ decomposes as $C(\tau)+Q(\tau)$ of~\eqref{eq:crossterm}. The model-correct test for a first-order channel is $C$'s linear coefficient, against the pre-fit reference of Section~\ref{sec:taxonomy}: same formation and seed at zero lag, same noise stream.

\begin{table}[!t]
\centering
\caption{Identifying the two terms of~\eqref{eq:crossterm}: paired decomposition per plant, against a same-maneuver zero-lag baseline on the same noise stream. Fitted forms $C(\tau)=c_1\tau+c_2\tau^2$, $Q(\tau)=q_2\tau^2+q_3\tau^3$ (OLS without intercept on the replicate-averaged curve; both vanish at $\tau=0$ by construction). $c_1$'s interval is cluster-aware (unit: formation, only four on the reduced plant, so conditional on those four draws; nonparametric cluster bootstraps are weak at that count); the rest are percentile multiplicity-weighted bootstraps over the (formation, seed) replicate on the reduced plant, the seed on the multibody, all per-comparison and unadjusted. The linear cross term is strictly positive on both plants, consistent with Corollary~\ref{cor:smooth}: the executed rule carries a first-order channel driven by estimate-level twist disagreement. Coefficients are window summaries of the paired ensemble, not plant constants, hence not comparable across plants; $q_3$ appears because the text's crossover isn't recoverable from $q_2$ alone.}
\label{tab:mixture}
\footnotesize
\setlength{\tabcolsep}{1.5pt}
\begin{tabularx}{\columnwidth}{@{}lXX@{}}
\toprule
term & linear coeff. & quadratic / cubic coeff.\\
\midrule
\multicolumn{3}{@{}l}{\emph{Reduced plant ($n=24$ replicates)}}\\
$C(\tau)=2\mathbb{E}\langle e_0,\Delta_\tau\rangle$ & $c_1=0.056\,[0.030,0.083]$ & $c_2=-0.004\,[-0.005,-0.003]$\\
$Q(\tau)=\mathbb{E}\|\Delta_\tau\|^2$ & --- & $q_2=0.056\,[0.047,0.066]$\\
 & & $q_3=0.085\,[0.064,0.105]$\\
\midrule
\multicolumn{3}{@{}l}{\emph{Multibody plant ($n=24$ seeds)}}\\
$C(\tau)$ & $c_1=0.999\,[0.843,1.209]$ & $c_2=-0.163\,[-0.220,-0.113]$\\
$Q(\tau)$ & --- & $q_2=2.155\,[1.808,2.591]$\\
 & & $q_3=-0.362\,[-0.557,-0.182]$\\
\midrule
\multicolumn{3}{@{}l}{\emph{same, restricted to the $6$-seed subset}}\\
$C(\tau)$ & $c_1=0.854\,[0.686,0.993]$ & $c_2=-0.168\,[-0.232,-0.102]$\\
$Q(\tau)$ & --- & $q_2=1.882\,[1.524,2.254]$\\
\bottomrule
\end{tabularx}
\end{table}

\begin{figure*}[!t]
\centering
\includegraphics[width=\textwidth]{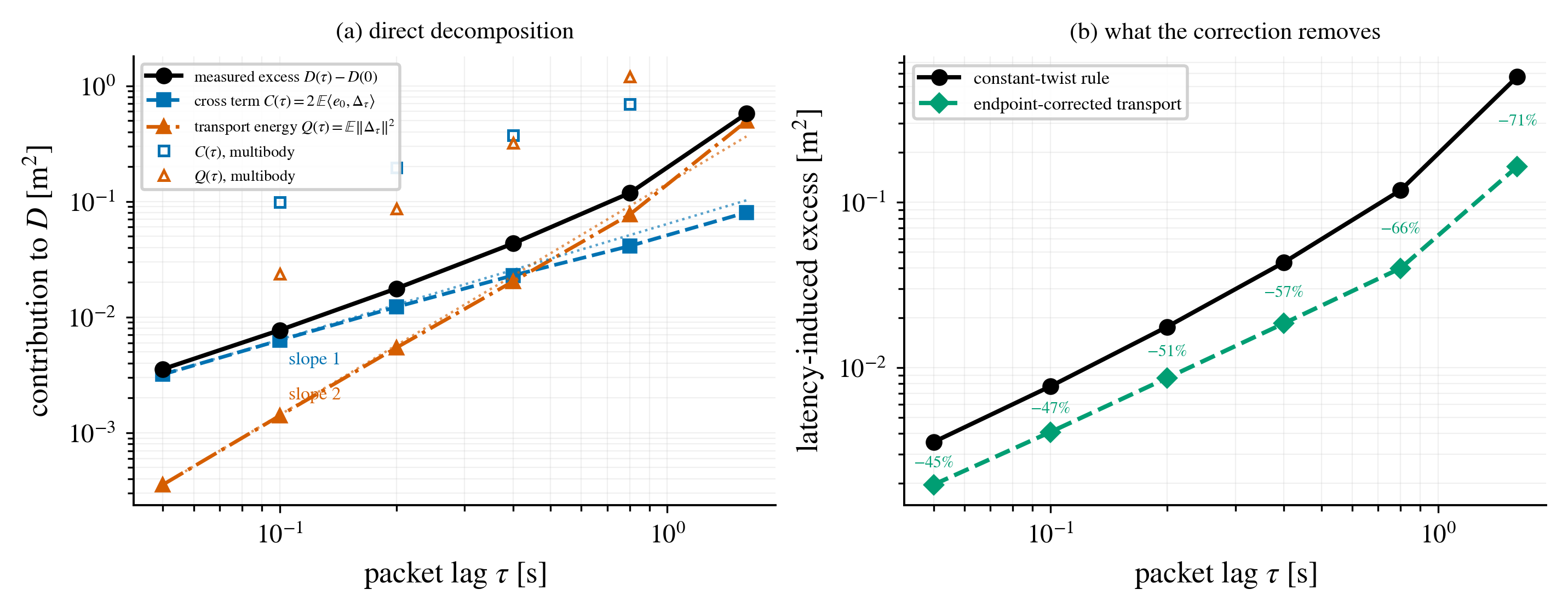}
\caption{The mechanism, measured rather than inferred ($24$ reduced-plant replicates, paired at matched noise). \emph{(a)} The disagreement excess against a same-maneuver zero-lag baseline splits into two contributions: $C(\tau)$ rides slope~1, dominating at small lag; $Q(\tau)$ rides slope~2 over $\tau\le\SI{0.8}{\second}$, overtaking $C$ beyond $\tau\approx\SI{0.5}{\second}$ and steepening past slope~2 in the final octave. The slope-1 term is strictly positive, as a first-order channel requires. \emph{(b)} What endpoint-corrected transport~\eqref{eq:endpoint} removes against the constant-twist rule~\eqref{eq:composite}: $45\%$ of the excess at $\tau=\SI{0.05}{\second}$, growing to $71\%$ at $\SI{1.6}{\second}$, for three extra doubles per packet. The estimate-level term is halved, not retired: the endpoint average still carries one offset-free endpoint (Prop.~\ref{prop:endpoint}).}
\label{fig:mechanism}
\end{figure*}

Each formation–seed arm runs twice, at lag $\tau$ and zero, on identical noise (depending only on seed and formation, never $\tau$), giving paired increment $\Delta_\tau=e_\tau-e_0$ in the left-invariant coordinates of~\eqref{eq:disagreement}. On the reduced plant the decomposition separates cleanly ($24$ replicates keyed on (formation, seed); Fig.~\ref{fig:mechanism}(a), Table~\ref{tab:mixture}): the split $D(\tau)-D(0)=C(\tau)+Q(\tau)$ closes to $2\times10^{-16}$, confirming bookkeeping, not the model (\eqref{eq:crossterm} is an identity). The finding is which term carries which order: $C$ is linear and strictly positive ($c_1=0.056,[0.030,0.083]$, $c_2=-0.004,[-0.005,-0.003]$); $Q$ carries no linear term, riding slope $2$ to $\tau=\SI{0.8}{\second}$ ($q_2=0.056,[0.047,0.066]$, cubic $q_3=0.085,[0.064,0.105]$ taking over in the last octave); $C$ exceeds $Q$ by an order of magnitude at $\tau=\SI{0.05}{\second}$, overtaken beyond $\tau\approx\SI{0.5}{\second}$. Consistent with, but not a derivation of, Corollary~\ref{cor:smooth}'s first-order structure: the decomposition is an identity, and $\Delta_\tau$ is the difference of two full trajectories after many updates, not the single-edge residual Propositions~\ref{prop:identity}–\ref{prop:exact} govern.

The attachment geometry gives an independent test by scaling that channel with a known factor: the full trivialization $\Ad_{T(a)}\Ad_{m(\hat s)}$ multiplies each agent's yaw-rate reconstruction by its own moment arm, $|a|\in[3.24,4.00],\si{\meter}$ here, amplifying the inter-agent twist disagreement $\varepsilon_{ij}$ Corollary~\ref{cor:smooth} names while leaving deterministic transport exact (frozen-shape null holds to $10^{-12}$ across levers). Proposition~\ref{prop:exact} predicts the common-attachment specialization's error grows faster than truth error once the attachment term is restored, and vanishes absent a turn (by~\eqref{eq:phigs}, proportional to yaw rate). Both hold: the error is turn-gated, so straight towing pays nothing however long the moment arm, while turning pays the factors below. At matched fusion against the reported configuration, the levered arm runs $1.30\times$ on disagreement versus $1.13\times$ on pre-anchor drift over $n=16$ maneuvering seeds (geometric means; per-seed ranges $[0.58,2.20]$, $[1.11,1.14]$); on straight-tow it is essentially free, $1.004\times$/$0.976\times$ (the latter fractionally better), confirming the lever moves exactly the turn-driven channel. A larger $2.88\times$-vs-$1.51\times$ separation comes from comparing the levered arm directly with the reported one, but that pair also differs in packet-consumption schedule, so the matched contrast is the measurement and this pair only an upper bound.

Repeating the decomposition on the multibody plant tests whether the structure transfers: it does. Pairing is exact here (sensor streams carry no $\tau$-dependence, so paired runs share the trajectory bit-identically); over $24$ seeds the split again closes to $2\times10^{-16}$, and $C$ is again linear and strictly positive, $c_1=0.999,[0.843,1.209]$, against quadratic-dominated $q_2=2.155,[1.808,2.591]$, crossover near $\tau\approx\SI{0.46}{\second}$. Per-seed $c_1$ ranges $0.512$--$2.873$, median $0.949$, all $24$ positive; a $6$-seed subset gives $c_1=0.854,[0.686,0.993]$, $q_2=1.882,[1.524,2.254]$, still positive and the same order. Structure transfers across plants; the coefficient does not ($0.999$ vs.\ $0.056$): order is a property of the algorithm, amplitude of the plant.

A single-power fit summarizes the mixture's range dependence: fitting $D-D_{\rm straight}(\tau)$ as one power over the six tested lags $\tau\in\{0.05,0.1,0.2,0.4,0.8,1.6\},\si{\second}$ ($D_{\rm straight}$ from a per-$\tau$ matched straight-tow control) gives excess exponents $1.098$, $1.078$ on the two plants, both between one and two as a positive-linear-plus-positive-quadratic mixture implies; neither is a scaling law. On the multibody plant the honest uncertainty is the fit window, not the sampling: the formation-cluster bootstrap gives $[1.06,1.14]$ reduced but a degenerate $[1.077,1.078]$ multibody, since formation-to-formation variation there is almost pure amplitude, cancelling in a log--log slope. Leave-one-lag-out sensitivity is more honest, moving the exponent over $[0.84,1.28]$ and $[0.94,1.18]$ respectively. On the pre-specified six-lag grid the cross-plant equivalence test passes, $+0.020,[-0.017,+0.059]\subset[-0.2,0.2]$, but not robustly: refit on the $[0.4,1.6],\si{\second}$ sub-window and the difference becomes $+0.319$, outside the band. Only $C$'s coefficient, the model-correct statistic, stays strictly positive under every window.

The coefficient does not depend on how replicates are aggregated, but its interval does. Fitting at the replicate level, as the mean of $24$ per-replicate fits or one pooled regression over $144$ cells, returns $c_1=0.05648$ every time, matching the published estimator to five decimals: the design is balanced, the fit linear in its coefficients. Only the uncertainty changes: clustering on formation (only four exist) widens the interval from $[0.048,0.065]$ to $[0.030,0.083]$, correcting the published interval's wrong treatment of the $24$ replicates as independent. Weighting the pooled fit by inverse across-replicate variance at each lag, removing the largest lag's dominance, shifts the point estimate to $0.062$. What survives every choice is the sign: all $24$ per-replicate fits give $c_1>0$ (range $0.015$--$0.102$), no estimator or interval reaching zero, so we report the wider interval and rest the claim on sign and order, not the constant.

\subsection{Event-Level Validation of Proposition~\ref{prop:exact}}
\label{sec:res_edge}
Everything above decomposes a squared, closed-loop functional; Propositions~\ref{prop:identity} and~\ref{prop:exact} concern one fusion event on one edge. Calling $\mathbb{E}|\Delta_\tau|^2$ a transport energy assumes rather than shows that link; we test the proposition where it lives. Along recorded transits we snapshot each fusion event's pre-consumption inputs and recompute, through the estimator's own transport map, $r_{ij}$, live disagreement $\delta_{ij}$, effective generator $\bar\xi_j$, and hence $A_{ij}$. Regressing the measured transport-induced part $r_{ij}-\delta_{ij}$ on the first-order prediction $\tau J_r^{-1}(\delta_{ij})[A_{ij}]$ gives slope $0.989$, clustered interval $[0.987,0.990]$, $R^2=0.997$. Four lags $\times$ four formations $\times$ three seeds give $48$ simulations in $12$ matched (formation, seed) clusters of four lag arms: $1920$ events, $160$ per cluster. Within-cluster events are serially correlated, so resampling is by cluster, not event; twelve clusters make the interval small-sample, read as indicative. The fit is unweighted on the stacked $\seof$ coordinates (meters, radians), with $J_r^{-1}$ evaluated from its defining relation by central difference, not closed form, removing sign-convention risk. The intercept, $1.9\times10^{-4}$, is four orders below the signal, not carrying the fit. Per lag the slope is $1.0000$, $0.9997$, $0.9974$, $0.9863$ at $\tau=0.05,0.1,0.2,\SI{0.4}{\second}$, departing from unity with growing lag, as a truncated expansion requires. The component split is sharper: translation rows return $0.988$, the yaw row $1.0000$, as the geometry demands, since the bottom row of every $\SEof$ adjoint is $(0,0,1)$ and yaw carries no truncation error at any lag. Proposition~\ref{prop:exact} thus describes the executed single-edge residual within one percent across the short-lag grid, exactly in yaw.

\begin{figure*}[!t]
\centering
\includegraphics[width=\textwidth]{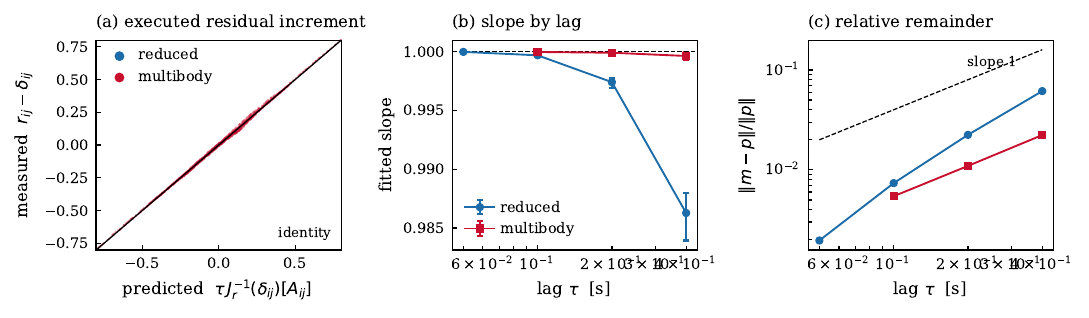}
\caption{First-order expansion tested event by event against the residual it expands, on both plants. \textbf{(a)}~Measured transport-induced increment $r_{ij}-\delta_{ij}$ against the Proposition~\ref{prop:exact} prediction $\tau J_r^{-1}(\delta_{ij})[A_{ij}]$, one point per $\seof$ component per event; identity line drawn, not fitted. \textbf{(b)}~Fitted slope by lag, clustered intervals; the prediction is~$1$, the departure growing with lag as truncation requires. \textbf{(c)}~Relative remainder $|m-p|/|p|$ against lag, rising with $\tau$ on both plants, as a second-order remainder does and a fit residual would not. Points are re-derived through the estimator's own transport map: the rule as specified, not a reimplementation.}
\label{fig:edgeres}
\end{figure*}

The same test is tighter still on the deployment plant, where the recorded transport and residual recover the receiver's pre-fusion pose exactly, no instrumentation needed: over $2700$ events in $15$ runs, slope $0.9997$, $[0.999,1.000]$, $R^2=0.9996$; per lag $1.0000$, $0.9999$, $0.9996$ at $\tau=0.1,0.2,\SI{0.4}{\second}$. The local expansion therefore describes the executed residual on both plants, not only in the reduced kinematics; Figure~\ref{fig:edgeres} shows all three views.

Proposition~\ref{prop:exact}'s hypotheses are checked directly, not inferred from which channels fired: a pose-writing correction can leave a small increment while a large one invalidates the expansion; the magnitude is the condition, the channel only explains it. Condition~(ii), $|\Omega_j|+\tau|\hat\xi_{\text{self}}|=O(\tau)$, holds cleanly: that sum over $\tau$ has median $1.55$, $1.65$, $1.67$, $1.70$ across $\tau=0.05$--$\SI{0.4}{\second}$ on the reduced plant and $2.20$, $2.31$, $2.58$ on the multibody plant, near-constant over a lag decade, as asserted. Condition~(i) holds by a wide margin: the yaw of $\delta_{ij}$ never exceeds $\SI{0.0072}{\radian}$, $\SI{3.13}{\radian}$ from the branch cut, so $J_r^{-1}$ is evaluated far from where it loses conditioning. The right-Jacobian factor, computed at central-difference step $10^{-6}$, varies under $3\times10^{-9}$ relative across steps $10^{-4}$--$10^{-8}$.

Measured increment and predictor are built from the same three poses, so the regression tests the first-order truncation in the effective endpoint mismatch $A^{\text{eff}}_{ij}$ (Proposition~\ref{prop:exact}, part~(B)) and does not independently identify the physical source. Attributing the first-order term to same-instant reconstruction disagreement $\varepsilon_{ij}$ requires Corollary~\ref{cor:smooth}, whose smooth reset-free hypothesis the executed windows violate: the direction channel fires at $\SI{20}{\hertz}$ throughout. We therefore report it as a theoretical reading and test only what the data can carry.

\subsection{What the Endpoint Correction Removes}
\label{sec:res_endpoint}
 
The floor is noise-driven, and Proposition~\ref{prop:exact} names the channel. Its frozen, noise-free limit vanishes to machine precision on the reduced plant: no absolute channel drives the separated trim, so hypothesis (iv) holds identically; every agent commits the same fast-forward and agrees regardless of its error. On the multibody plant, the docking beacon holds the trim active at $|\hat m_\xi|\approx0.11$, at or near its per-component clamp, and the same limit leaves exactly the $\tau|\hat m_\xi|$ residual (iv) excludes.
 
A deterministic experiment locates the operating regime: integrating a prescribed smooth, non-commuting load twist, the constant-twist rule's residual rides $\tau^{1.96}$, second order because $A_{ij}$ is itself first order there (measured $\tau^{0.96}$), so smooth shape motion alone cannot produce the first-order channel. A $\tau$-independent twist disagreement $\varepsilon\in\{0,\,3\times10^{-3},\,10^{-1}\}$ drives that order through $1.96$, $1.10$, and $0.97$, and the realized odometry noise ($\sigma\approx10^{-2}$ surge, $3.5\times10^{-3}\,\si{\radian\per\second}$ yaw rate) places the closed loop firmly on the linear side. The first-order channel is therefore fed by estimate-level disagreement (noise, bias, shape error), not by the omitted shape-rate correction, whose deterministic contribution is second order.
\begin{figure*}[!t]
\centering
\includegraphics[width=\textwidth]{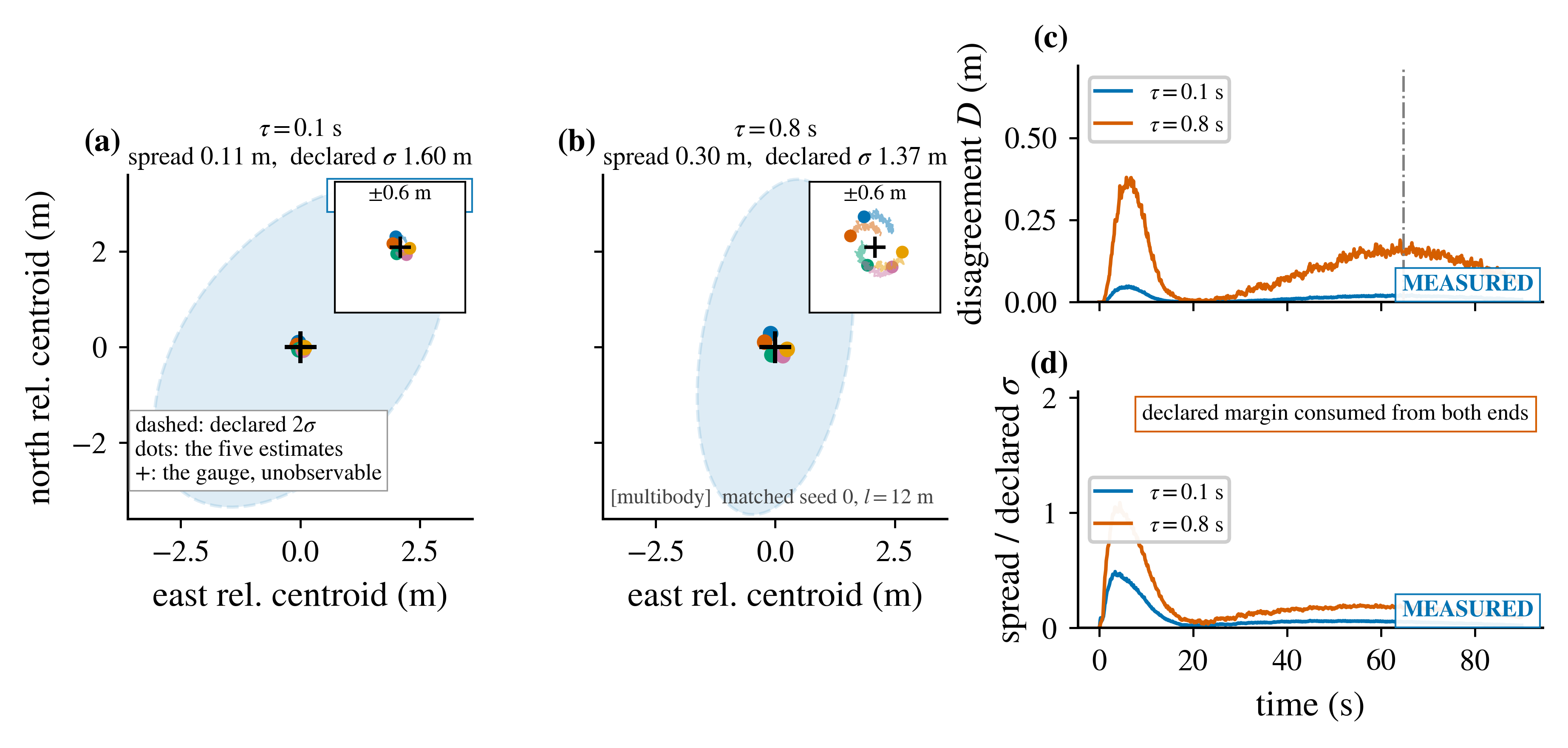}
\caption{Price of staleness on a recorded transit, matched seed and maneuver (multibody plant, $l=\SI{12}{\meter}$; the runs differ only in $\tau$). \textbf{(a)},\textbf{(b)}~The five per-agent estimates in the gauge quotient (positions relative to the fleet centroid, where the consistency claim lives); declared $2\sigma$ dashed; inset: the knot at $\pm\SI{0.6}{\meter}$. The realized spread widens, $0.11$ to $\SI{0.30}{\meter}$, while the declared $\sigma$ narrows, $1.60$ to $\SI{1.37}{\meter}$. \textbf{(c)}~$8\times$ the staleness costs $8.1\times$ the median $D$ at unchanged absolute error ($1.89$ against $\SI{1.91}{\meter}$): with no anchor engaged, that error is the common $\SEof$ gauge, so staleness moves the disagreement, not the gauge. Spreads are meter-scale quotient distances, not $D$, which by~\eqref{eq:disagreement} is squared ($\si{\meter\squared}$); only the ratio in (c) is dimensionless. \textbf{(d)}~Realized spread over declared $\sigma$ is consumed from both ends at once: the closed-loop signature of Proposition~\ref{prop:exact}'s first-order channel.}
\label{fig:staleness}
\end{figure*}
 
Matched closed-loop transits show the same split (Fig.~\ref{fig:staleness}).
 
A transport oracle sizes the stakes: the same closed loop and noise, each stale packet fast-forwarded by the true load displacement over the lag; a paired diagnostic, not a deployable estimator. Its floor is flat, slope $-0.01\,[-0.07,0.05]$ against the paper rule's $1.29\,[1.23,1.35]$, and its reduction grows from $2.0\times$ at $\tau=\SI{0.1}{\second}$ to $76\times\,[72,81]$ at $\SI{1.6}{\second}$: within this estimator, no residual $\tau$-dependence survives exact transport. Both slopes are raw-$D$ fits over the oracle comparison window, not the excess exponents above: the oracle arm lacks a matched zero-lag control to subtract $D_{\mathrm{same}}(0)$, so the pairing licenses only the between-arm contrast. The oracle is a within-architecture reference and ranks neither independently designed smoothers nor out-of-sequence estimators~\cite{barshalom2002oosm}.
 
The endpoint-corrected transport of Proposition~\ref{prop:endpoint} closes part of that gap (Fig.~\ref{fig:mechanism}(b)), removing $45\%$ of the latency-induced excess at $\tau=\SI{0.05}{\second}$, $71\%$ at $\SI{1.6}{\second}$, and $56\%$ on average, for three doubles per packet. Both terms move as Remark~\ref{rem:halving} predicts from a single cause: $c_1=0.056\to0.032$ ($0.562\,[0.555,0.568]$ vs.\ the predicted $0.50$) and $q_2=0.056\to0.016$ ($0.29\,[0.26,0.31]$ vs.\ $0.25$). The halving hypothesis fixes only direction and order, both confirmed; the executed coefficients are estimator-dependent at the $10$--$25\%$ level. The sharper single-channel reading fails its own test: a common factor $\theta$ on $a$ would force $q_2$-ratio $=(c_1\text{-ratio})^2=0.316$, excluded by the measured $[0.26,0.31]$, and the endpoint increment, correlated with the paper increment at $\rho=0.954\,[0.947,0.960]$, keeps $1-\rho^2=9.1\%\,[7.9,10.4]$ of its variance unexplained. We therefore reserve both constants as window summaries.
 
A delay-aware comparator separates what the correction supplies from what buffering alone recovers: it rolls the receiver back to the packet's timestamp along an odometry-only shadow pose (keeping the correction out of the consensus loop), forms the correction there against the matched-time estimate, and applies it forward, consuming exactly the packet contents the constant-twist rule consumes, so the contrast is in architecture, not information. Over $12$ replicates at each of six lags it lowers the terminal-window disagreement by $1.2,\,1.9,\,2.4,\,2.1,\,1.8,\,8.5\%$ at $\tau=0.05,0.1,0.2,0.4,0.8,\SI{1.6}{\second}$, while the endpoint rule, carrying the sender's twist and thus new information, runs $14,\,23,\,35,\,48,\,62,\,70\%$ below the same baseline on the same cells. Buffering relocates the missing information; it does not supply it. Both contrasts carry to the deployment plant: the endpoint rule reduces the multibody floor by $15$--$27\%$, and the shadow rollback sits within $3\%$ of the constant-twist rule.
 
\subsection{Implementation Properties and Premise Checks}
\label{sec:res_impl}

Four checks underpin the headline results. Cable tension recovered from the vessel Newton residual is positive at every evaluation sample, with a minimum of $\SI{538}{\newton}$ over $25$ seeds and $125$ agent-windows, so clause~(T) held wherever it was needed. Consuming a tick’s packets at one base point removes the $2.9$–$8.5\%$ schedule swing a sequential sweep carries and improves the anchored normalized error by $0.90\times$ and $0.88\times$ on the straight and turning cells. The covariance path carries no consistency guarantee, and its realized calibration is conservative on the evaluated windows: in-gate fractions of $0.958$, $0.947$ and $0.951$ against a nominal $0.95$, from three seeds with serially correlated samples. And one asymmetry of the executed rule is measurably inert—running the fusion transport bias-corrected instead of raw reproduces the production arm bit-identically, because the frozen bias states never leave zero, so that asymmetry cannot be the origin of the first-order channel. Two candidate sources remain unseparated: the drift trim, which propagation adds and transport omits, and the frozen biases themselves. Appendix~\ref{app:config} carries the diagnostics.

\subsection{Ablating the Constraint Reconstruction}
\label{sec:res_ablation}

Removing the reconstruction \emph{from packet transport}, while keeping the propagation reconstruction and the full fusion path, costs progressively more as packets age—the dependence it exists to buy. On the anchored multibody cell at matched seeds, the ablated arm’s pre-anchor drift against truth runs $0.761\times$, $1.128\times$, $1.632\times$ and $2.111\times$ the paper rule’s at $\tau=0.1,0.2,0.4,\SI{0.8}{\second}$, and its disagreement is $2.43\times$ to $11.77\times$. The truth-referenced advantage is therefore monotone in the lag and crosses over between $0.1$ and $\SI{0.2}{\second}$: at the shortest lag tested, the ablation is the \emph{more} accurate rule against truth, by $24\%$, while already costing $2.4\times$ in disagreement. Fresh packets leave a better transport model little to buy, and mutual agreement and truth error can move in opposite directions—which is why we report both throughout. The size of the penalty is set by the cell, and only its direction is common: on an unanchored attribution cell the same comparison reads $1.46\times$ in disagreement at $\tau=\SI{0.4}{\second}$ against $7.06\times$ on the anchored cell.

\subsection{Dock Accuracy, and What It Does Not Establish}
\label{sec:res_dock}

Over $50$ dock transits, the anchored load-position error at the docking window is $\SI{0.196}{\meter}$ median, $\SI{0.581}{\meter}$ ninetieth-percentile, and $\SI{0.967}{\meter}$ worst case, with $82\%$ inside the $\SI{0.5}{\meter}$ criterion. The zero-latency complete-graph reference achieves $\SI{0.069}{\meter}$ median and $96\%$; zeroing the transport gives $\SI{0.435}{\meter}$ and $60\%$. Dead reckoning reaches $\SI{0.064}{\meter}$ in position but $19.7^\circ$ in heading error, and is useless: position alone does not describe a docking state. All figures are anchored, measured after fiducial acquisition over the declared docking window, not steady-state values.

That $\SI{0.5}{\meter}$ criterion is campaign-declared, not an operational tolerance from practice, and the requirement of caisson placement or float-over installation is unestablished; without it, the numbers cannot be called sufficient for anything: they state what the filter achieves and leave the comparison open. None of it is closed-loop. The controller consumes only odometry and cable direction, so the plant trajectory is bit-identical under the paper rule, dead reckoning, or consensus, while the estimates diverge by up to $\SI{226}{\meter}$ on the dogleg transit. This demonstrates an estimator alongside an automated transit, not a transit that depends on it.

Closing the loop is not merely more work; the obstacle shapes what a follow-up can measure. The paired decomposition of~\eqref{eq:crossterm} requires the lag arm and its zero-lag control to share a plant trajectory, making $e_0$ and $e_\tau$ one realization differing only in the lag. Feeding the estimate to the controller makes the trajectory lag-dependent and breaks the common-random-number pairing, leaving $C(\tau)$ and $Q(\tau)$ inseparable by this construction. A closed-loop demonstration is therefore a separate experiment the decomposition campaign cannot absorb; this is the honest reason the paper reports the estimator outside the loop, and why a feasibility arm must be excluded from, not added to, the paired analysis.

\subsection{Baselines}
\label{sec:res_baselines}

Table~\ref{tab:baselines} places the estimator against dead reckoning and against zeroing the transport while retaining the fusion path. B2 separates the two metrics: it leaves a fleet that agrees with itself more than an order of magnitude better than dead reckoning, yet is $467\times$ worse than DIEKF-$\Sigma$ against truth. The other direction deserves equal billing: \emph{before} the anchor, dead reckoning’s drift of $\SI{1.91}{\meter}$ is within $14\%$ of DIEKF-$\Sigma$'s $\SI{1.68}{\meter}$, so the truth-referenced benefit of the entire fusion architecture over the unanchored transit is small. That is what Theorem~\ref{thm:gauge} predicts—no edge rule removes a common-mode drift—and it is why the anchored column, not the drift column, is where fusion earns its place. \textbf{B1} is the strongest reference we measure, the same architecture at near-zero lag \emph{and} on the complete graph rather than $C_5$; over six matched seeds it reduces the anchored pose error by $61\%$, but because it changes topology and lag together, that figure bounds joint headroom and does not attribute it to latency. Two comparators a reader will want are absent, and nothing here substitutes for them: a delayed centralized invariant filter and a fixed-lag smoother.

\begin{table}[!t]
\centering
\caption{Baselines on the multibody plant: an illustrative scorecard, not general evidence---means over $n=3$ seeds, which supports the order of the separations and not their magnitudes; anchored error and pre-anchor drift in meters, $D$ the disagreement functional.}
\label{tab:baselines}
\footnotesize
\begin{tabularx}{\columnwidth}{@{}lYYY@{}}
\toprule
arm & anchored & $D$ & drift\\
\midrule
DIEKF-$\Sigma$ & $0.126$ & $0.008$ & $1.68$\\
B0 dead reckoning & $0.259$ & $19.8$ & $1.91$\\
B2 transport zeroed & $58.9$ & $0.761$ & $8.35$\\
\bottomrule
\end{tabularx}
\end{table}

\section{Discussion}
\label{sec:discussion}

The constraint introduces a measurement channel absent from the original problem statement. We quantify the portion of the staleness cost eliminated by an improved rule at the level of the single edge: the single-edge expansion predicts the executed residual with slopes 0.989 and 0.9997 on the two plants. We assume only that the closed-loop coefficient is inherited. The decomposition in equation~\eqref{eq:crossterm} is an identity. The quantity $\Delta_\tau$ is the difference of two complete trajectories after multiple updates, not the one-edge residual. Both quantities are consistent with a first-order channel, but only the edge-level result is derived.

Equation~\eqref{eq:mismatch_orders} constrains the remedy more precisely than an order count. The quadratic term is a quadrature error eliminated by the endpoint average. The linear term is an estimate-level disagreement that the same correction reduces by a measured factor of 0.56 but does not eliminate, since one averaged endpoint retains the offset. Latency costs encode information about a neighbor's motion during the lag. This is not a bookkeeping issue that a buffer resolves. The architecture-matched rollback, with identical packet contents, recovers only 1 to 9 percent.

\subsection{Limitations}

\label{sec:limitations}

The residual expansion is local and conditional. We assume the $\Log$ injectivity domain and the absence of discrete correction within the window. The executed windows violate the second assumption without predictor degradation; this is empirical robustness over the realized correction sizes, not an extension of the theoretical result. We do not claim finite-lag or hybrid-system stability, and no theorem extends the single-edge term to the closed-loop coefficient.

All reported numbers employ $a_j\equiv0$ in the filter. The plants have true offsets of 3.24 to 4.00 meters. This plant–filter mismatch compensates for the disabled shape-motion correction rather than aligning with it. Bias states remain fixed. The load-rate state is inactive in production. The covariance fusion employs a CI-inspired heuristic without a consistency guarantee.

Validation is performed entirely in simulation. The two plants are independent in integrator, solver, and shape evolution. Both share the same sensing premise: each imposes the cable as a rigid bilateral distance constraint. Two solvers of a single idealization do not constitute validation of the constraint. A real towline exhibits mass, stretch, and sag. A fairlead sensor measures the tangent of a loaded hawser, not the chord, and slack transitions fall outside Assumption~\ref{ass:regime}. The controller does not use the estimate. This is estimation concurrent with a controlled transit, not closed-loop automation. A delayed centralized filter and a fixed-lag smoother are not included. Four formation clusters are tested. The smallest lag is one communication epoch. Configured loss and jitter arms are not reported. The anchor sweep does not rule out gain saturation or the fit window as contributors to the flat pin rate. The recommendation applies to the tested range and does not constitute a general design rule.

\section{Conclusion}
\label{sec:conclusion}

Under GNSS denial, a towing cable can be more than a mechanical constraint: it can become the fleet's shared measurement channel. We formulated distributed load-pose estimation for surface vessels towing a heavy load through a confined harbor and developed DIEKF-$\Sigma$, which reconstructs load twist from taut-cable geometry and carries stale neighbor packets forward. The constraint geometry is exact; the gauge structure is proved for frozen maps; the transport expansion is proved under smooth, propagation-only evolution and tested directly against the executed rule; and contraction is proved only for zero-lag fusion. Finite-lag behavior of the hybrid estimator is measured, not proved, and its stability boundary remains open.

The frozen-map analysis identifies exactly one global $\SEof$ gauge. A single full-pose dock fiducial observed by one of five vessels removes it fleet-wide through fusion alone. The measured network diffusion constant is $\SI{4.0}{\second}$ across three dock transits and $\SI{3.6}{\second}$ across eight calibration transits, while an observability test on the executed nine-state error places the gauge in the predicted load-block kernel. The production filter uses the reduced reconstruction with the shape-motion correction disabled, yet its value grows sharply with staleness: from $\tau=\SI{0.2}{\second}$ onward, the ablation is less accurate against truth, and at $\tau=\SI{0.8}{\second}$ it is $2.11\times$ worse in truth error and $11.8\times$ worse in disagreement. The residual decomposition further exposes a first-order estimate-level channel. Paired, matched-noise runs on two numerically independent plants yield a strictly positive linear coefficient incompatible with an $O(\tau^2)$ excess, and event-level validation matches the single-edge expansion within one percent. Transferring that channel to the terminal-window coefficient remains an explicit assumption. The endpoint correction nevertheless removes $45$--$71\%$ of the latency-induced excess for only three additional doubles per packet, roughly halving the estimate-level coefficient. The coefficients move in the predicted directions and near the predicted factors, but neither interval contains its target; Remark~\ref{rem:halving} is therefore rejected as an exact no-free-parameter law and retained as the mechanism the data support. Within the evaluated architecture, latency is a measurable design variable, not an unmodeled implementation detail.

Moving beyond simulation should be staged. First, one instrumented towline on a bollard-pull or scaled-tow rig should test the cable-direction channel against surveyed geometry. Because a fairlead sensor reads the tangent of a catenary with mass and stretch rather than the chord to the attachment point, this experiment must estimate the residual distribution and its tension dependence to determine whether the fixed-concentration von Mises model should become tension-dependent or heavy-tailed. Second, replay of logged tug telemetry should exercise propagation under real odometry noise, maneuvers, and inter-vessel timing while measuring $\varepsilon$, the quantity governing every order in~\eqref{eq:mismatch_orders}. Only then should a scaled-basin trial measure
disagreement against realized radio delay and the taut-cable duty cycle on which the trivialization depends. Docking accuracy belongs after the estimate enters the control loop; here, both plants ran the estimator alongside that loop.

These results make two extensions concrete: the state augmentation motivated by Proposition~\ref{prop:zetarel}, needed to unlock the levered estimator, and a delay-aware handler whose forward transport remains decoupled from fusion. The odometry-only shadow pose of Section~\ref{sec:res_endpoint} already demonstrates that separation; any full rollback must preserve it. 

\subsection*{Code and Data Availability}

The estimator, both simulation models, and the analysis needed to reproduce every reported quantity are available from the authors, together with the generating random seeds and configurations.

\balance
\bibliographystyle{IEEEtran}
\bibliography{references}

\appendix
\label{app:proofs}


\begin{proof}[Proof of Lemma~\ref{lem:triv}]
Write $g_L=(R(\theta),p_L)$ and place the attachment at the load-frame origin,
the general case composing with the constant translation $T(a_j)$. The cable of
length $l$ leaves the load in the load-frame direction $\sigma$, so the vessel
position is $p_j=p_L+R(\theta)\,l(\cos\sigma,\sin\sigma)$ and its heading is
$\theta_j=\theta+\sigma-\sigma_i$, the same cable having direction $\sigma_i$ in
the vessel frame. Hence
$g_L\,m(s_j)=(R(\theta)R(\sigma-\sigma_i),\,p_L+R(\theta)l(\cos\sigma,\sin\sigma))
=(R(\theta_j),p_j)=g_j$, with the world cable angle $\phi_w=\theta+\sigma$ by
construction and the length held identically,
$\|p_j-p_L-R(\theta)a_j\|=l$, which under the normalization $a_j=0$ is
$\|p_j-p_L\|=l$, the length being measured from the attachment point rather than
from the load origin. The edge maps follow:
$g_i^{-1}g_j=m(s_i)^{-1}g_L^{-1}g_L\,m(s_j)=m(s_i)^{-1}m(s_j)$ contains no
$g_L$, and rearranging gives $g_L=g_j\,m(s_j)^{-1}$, a quantity each agent forms
from its own pose and its own shape.

For~\eqref{eq:twistrecon}, differentiate $g_j=g_L\tilde m_j$ and left-translate:
$\zeta_j^\wedge=g_j^{-1}\dot g_j
=\tilde m_j^{-1}\bigl(g_L^{-1}\dot g_L\bigr)\tilde m_j+\tilde m_j^{-1}\dot{\tilde m}_j$,
so $\zeta_j=\Ad_{\tilde m_j^{-1}}\xi+\zeta_{\text{rel},j}$ with
$\zeta_{\text{rel},j}=(\tilde m_j^{-1}\dot{\tilde m}_j)^\vee$; inverting the
adjoint gives $\xi=\Ad_{\tilde m_j}(\zeta_j-\zeta_{\text{rel},j})$. Since
$T(a_j)$ is constant, $\dot{\tilde m}_j=T(a_j)\dot m(s_j)$ and
$\tilde m_j^{-1}\dot{\tilde m}_j=m(s_j)^{-1}\dot m(s_j)$, so the shape-rate term
does not see the attachment---which is why
Proposition~\ref{prop:zetarel} may work with $m$ alone.
\end{proof}

\begin{proof}[Proof of Propositions~\ref{prop:identity} and~\ref{prop:exact} and
Corollary~\ref{cor:smooth}]
For the identity, $\Omega_j$ is \emph{defined} by~\eqref{eq:omega}, so
$\hat G_j(t-\tau)=\hat G_j(t)\Exp(-\Omega_j)$ holds wherever the branch is valid,
whatever the sender did inside the window. Substituting into the executed
composite~\eqref{eq:composite} and writing
$E_{ij}(t)=\hat G_i(t)^{-1}\hat G_j(t)=\Exp(\delta_{ij})$ gives
$\hat G_i^{-1}T=\Exp(\delta_{ij})\Exp(-\Omega_j)\Exp(\tau\hat\xi_{\text{self}})$,
which is~\eqref{eq:exact_identity}. Nothing further is claimed at this stage: the
identity fixes no order, because $\Omega_j$ is unconstrained.

The order comes from hypothesis~\eqref{eq:small_increment}, not from the
identity. Under it both $-\Omega_j$ and $\tau\hat\xi_{\text{self}}$ are $O(\tau)$,
so first-order Baker--Campbell--Hausdorff composes them into
$\Exp(\tau A^{\text{eff}}_{ij}+O(\tau^2))$ with
$A^{\text{eff}}_{ij}=\hat\xi_{\text{self}}-\bar\xi_j$, their commutator entering
only at $O(\tau^2)$. Applying the defining expansion of $J_r^{-1}$ at the base
point $\delta_{ij}$, which hypothesis~(i) keeps uniformly conditioned,
\begin{align*}
r_{ij}&=\Log\!\bigl(\Exp(\delta_{ij})\Exp(\tau A^{\text{eff}}_{ij}+O(\tau^2))\bigr)\\
&=\delta_{ij}+\tau\,J_r^{-1}(\delta_{ij})\bigl[A^{\text{eff}}_{ij}\bigr]+O(\tau^2),
\end{align*}
which is~\eqref{eq:mismatch_general}. Were a finite pose reset to land inside the
window, $\Omega_j$ would be $O(1)$, $\bar\xi_j=\Omega_j/\tau$ would be $O(1/\tau)$,
and the composition step above would not apply.

For the corollary, smooth reset-free propagation in the body-twist convention
$\dot{\hat G}=\hat G\hat\xi^{\wedge}$ gives, by the Magnus expansion,
$\Omega_j=\int_{t-\tau}^{t}\hat\xi_j(u)\,du+O(\tau^3)$, whence
$\bar\xi_j=\hat\xi_j(t)-\tfrac{\tau}{2}\dot{\hat\xi}_j(t)+O(\tau^2)$ and
$A^{\text{eff}}_{ij}=\varepsilon_{ij}+\tfrac{\tau}{2}\dot{\hat\xi}_j+O(\tau^2)$,
which is~\eqref{eq:mismatch_orders}. At $\delta_{ij}=0$, retaining the
Baker--Campbell--Hausdorff commutator supplies the
$\tfrac{\tau^2}{2}[\varepsilon_{ij},\hat\xi_j]$ term.

For the design point of Remark~\ref{rem:designpoint}, hypothesis (iii) makes the
reconstructed twist the same constant $\xi$ at both agents across the window, so
with (i) and (iv) both estimates integrate $\dot{\hat G}=\hat G\xi^\wedge$ from a
shared value at $u=t-\tau$ and coincide for every later $u$; with (ii) and (v)
the stale packet is then exactly the receiver's estimate propagated backward by
$\tau$, which the composite reconstructs, so $r_{ij}=0$ at every $\tau$.
Constancy is what lets the composite, which applies only the endpoint value
$\hat\xi_{\text{self}}(t)$, reproduce that propagation exactly. Hypothesis (iv)
is not decorative: the implemented propagation integrates $\xi+\hat m_\xi$
while~\eqref{eq:composite} applies $\xi$ alone, so under (i)--(iii) and (v) with
$\hat m_\xi\neq0$ the two exponentials differ by $\Exp(-\tau\hat m_\xi)$ up to
$O(\tau^2)$ and $\|r_{ij}\|=\tau\|\hat m_\xi\|+O(\tau^2)$.
\end{proof}

\begin{proof}[Proof of Proposition~\ref{prop:endpoint}]
The trapezoidal rule matches $\int_{t-\tau}^{t}\hat\xi_j(u)\,du$ to $O(\tau^3)$,
and the second Magnus term with linearly interpolated twist is $O(\tau^3)$ once
the twists differ by $O(\tau)$, whereas the constant-twist rule retains the
$\frac{\tau^2}{2}\dot\xi$ term of~\eqref{eq:mismatch_orders}. The offset runs
through that same quadrature statement, and the time arguments must be kept,
since $\hat\xi_j(t-\tau)$ and $\hat\xi_j(t)$ differ at precisely the order in
question. Using only the definition
$\varepsilon=\hat\xi_{\text{self}}(t)-\hat\xi_j(t)$ at the common instant $t$,
split the exponent of~\eqref{eq:endpoint} as
$\frac{\tau}{2}(\hat\xi_j(t-\tau)+\hat\xi_{\text{self}}(t))
=\frac{\tau}{2}(\hat\xi_j(t-\tau)+\hat\xi_j(t))+\frac{\tau}{2}\varepsilon$. The
first term is the trapezoidal quadrature of the sender's own twist, so it
reproduces the first Magnus term $\Omega_j$ to $O(\tau^3)$ and carries no
offset; the entire offset contribution is the second, with weight $\tau/2$
rather than the $\tau$ of~\eqref{eq:composite}, because only the receiver-side
endpoint of the average is displaced by $\varepsilon$. First-order
Baker--Campbell--Hausdorff against $\Omega_j$, exactly as in
Proposition~\ref{prop:exact}, then gives~\eqref{eq:ep_orders}, the commutator
weight halving with the offset that generates it.
\end{proof}

\begin{proof}[Proof of Theorem~\ref{thm:gauge} and Corollary~\ref{cor:pin}]
Write $x_j\in\seof$ for the load component of the section at vertex $j$. By
Definition~\ref{def:sheaf} the coboundary on edge $e=(i,j)$ is
$(\delta x)_e=\Ad_{\tilde m_i}x_i-\Ad_{\tilde m_j}x_j$, so $x\in\ker\LF^L$ if and
only if $\Ad_{\tilde m_i}x_i=\Ad_{\tilde m_j}x_j$ on every edge. On a connected
graph this common value is a single element $c\in\seof$, whence
$x_j=\Ad^{-1}_{\tilde m_j}c$ for all $j$; conversely every such family
annihilates the coboundary. Because $\Ad$ is invertible,
$c\mapsto(\Ad^{-1}_{\tilde m_j}c)_j$ is a linear isomorphism
$\seof\to\ker\LF^L$, which is~\eqref{eq:kernel}, and no shape coordinate appears
in this restricted problem. Separately, on the full stalks
$\seof\oplus\mathbb{R}^2$ every restriction map of Definition~\ref{def:sheaf}
factors through the projection onto the load block, so the coboundary vanishes
identically on the shape block and all $2N$ shape coordinates lie in $\ker\LF$
unconditionally, as asserted after that definition.

For part~(a) of the corollary, an absolute pose channel at agent $a$ adds a
vertex potential $x_a^\top R_a^{-1}x_a$, full rank on the load block, to the
Dirichlet energy $x^\top\LF^L x$. Any nonzero element of $\ker\LF^L$ has
$x_a=\Ad^{-1}_{\tilde m_a}c\neq0$, so the augmented form has trivial kernel: the
gauge is removed and its $\lambda_{\min}$ is strictly positive.
\end{proof}

\begin{proof}[Proof of Proposition~\ref{prop:zetarel}]
Represent $m\in\SEof$ as
$\left[\begin{smallmatrix}R(\phi)&t\\0&1\end{smallmatrix}\right]$ with
$\phi=\sigma-\sigma_i$ and $t=l(\cos\sigma,\sin\sigma)^\top$, so
$m^{-1}\dot m=\left[\begin{smallmatrix}R(\phi)^\top\dot R(\phi)&R(\phi)^\top\dot t\\0&0\end{smallmatrix}\right]$.
Throughout this proof
$\mathcal{J}=\left[\begin{smallmatrix}0&-1\\1&0\end{smallmatrix}\right]$ denotes
the generator of $SO(2)$; it is \emph{not} the $J$ of the adjoint
in~\eqref{eq:adjoint}, which carries the opposite sign,
$Jt=(t_y,-t_x)^\top=-\mathcal{J}t$. With $R'(\phi)=R(\phi)\mathcal{J}$ we get
$R(\phi)^\top\dot R(\phi)=\dot\phi\,\mathcal{J}$, whose $\eta$-component is
$\dot\phi=\dot\sigma-\dot\sigma_i$. For the translation,
$\dot t=l\dot\sigma\,\mathcal{J}(\cos\sigma,\sin\sigma)^\top$; since
$\mathcal{J}$ commutes with every planar rotation,
$R(\phi)^\top\dot t=l\dot\sigma\,\mathcal{J}R(-\phi)(\cos\sigma,\sin\sigma)^\top
=l\dot\sigma\,\mathcal{J}(\cos\sigma_i,\sin\sigma_i)^\top$, using $R(-\phi)$ to
carry the unit vector at angle $\sigma$ to the one at angle
$\sigma-\phi=\sigma_i$; this is the first component
of~\eqref{eq:zetarel_closed}.

For the second claim, the rotation block of a product in $\SEof$ is the product
of rotation blocks, so $\mathrm{yaw}$ is additive under composition:
$\mathrm{yaw}(\Exp(\Delta t\hat\xi))=\Delta t\hat\xi_\eta$ gives
$\mathrm{yaw}(\hat G\Exp(\Delta t\hat\xi))=\mathrm{yaw}(\hat G)+\Delta t\hat\xi_\eta$
exactly at every $\Delta t$ rather than to leading order, so
$\dot{\mathrm{yaw}}(\hat G)=\hat\xi_\eta$ under the propagation
of~\eqref{eq:slaved}, and $\dot{\hat\phi}=\hat\zeta_\omega-\hat\xi_\eta$ follows
from differentiating $\hat\phi=\hat\theta_a-\mathrm{yaw}(\hat G)$. The same
additivity, applied to $\Ad_{T(a)}\Ad_{m(\hat s)}=\Ad_{T(a)m(\hat s)}$, gives
the adjoint of~\eqref{eq:adjoint} for every $(R,t)\in\SEof$: the bottom row is
$(0,0,1)$ regardless of $(R,t)$, so with the drift trim inactive the
$\eta$-row of~\eqref{eq:slaved} reduces
to $\hat\xi_\eta=\hat\zeta_\omega-\zeta_{\text{rel},\eta}$ irrespective of $a$ or
$\hat s$. Substituting $\zeta_{\text{rel},\eta}=\hat\zeta_\omega-\hat\xi_\eta$
gives $\hat\xi_\eta=\hat\zeta_\omega-(\hat\zeta_\omega-\hat\xi_\eta)=\hat\xi_\eta$,
and a nonzero $\hat m_{\xi,\eta}$ only adds the same constant to both sides.
\end{proof}

\section{Executed Configuration and Diagnostics}
\label{app:config}

This appendix carries what a reimplementation needs and what the secondary
claims rest on, so the paper is self-contained.

\subsection{Estimator Jacobians and Covariance Path}

\subsubsection{Propagation}

Pose and covariance propagate as $\hat G\leftarrow\hat G\Exp(\Delta t\,\hat\xi)$
and $\Phi P\Phi^\top+Q$, with $\Phi_{GG}=\Ad_{\Exp(-\Delta t\hat\xi)}$ and
couplings
\begin{equation}
\label{eq:appphi}
\Phi_{G\beta}=-\Delta t\,\Ad_{\tilde m}(\zeta_x,0,0)^\top,\quad
\Phi_{Gb}=-\Delta t\,\Ad_{\tilde m}(0,0,1)^\top,
\end{equation}
and, when the shape-motion correction is active,
$\Phi_{G\eta}=\Delta t\,\Ad_{\tilde m}(-l\sin\hat\sigma_i,\,l\cos\hat\sigma_i,\,1)^\top$,
zero otherwise since $\eta$ then does not enter the slaved twist. The declared
process noise on the pose block is
$Q_G=\mathrm{diag}(4\times10^{-2},2\times10^{-2},10^{-3})\,\Delta t$, and the
heading and rate random walks carry $Q_\theta=2.4\times10^{-7}$ and
$Q_\eta=10^{-4}$ as continuous-time intensities.

\subsubsection{The Shape-to-Pose Block}

Because $\hat\xi$ depends on $\hat s$ through $\Ad_{m(\hat s)}$ there is a
further coupling $\Phi_{Gs}$, truncated to zero in every campaign before the
present revision. Restoring it is not merely differentiating the slaved twist:
$\hat\sigma$ is reconstructed rather than propagated, so the stored $\hat\sigma$
carries nothing forward and the chain rule places its sensitivity on
$\hat\sigma_i$, through $\partial\hat\sigma/\partial\hat\sigma_i=1$, and on the
pose error, through $\partial\hat\sigma/\partial e_{G,\theta}=-1$. The rotation
parts of $\partial_\sigma\!\Ad_m$ and $\partial_{\sigma_i}\!\Ad_m$ then cancel,
leaving
\begin{equation}
\label{eq:phigs_app}
\Phi_{G\sigma}=0,\qquad
\Phi_{G\sigma_i}=\Delta t\,l\,\hat\zeta_\omega
  \bigl(\cos\hat\sigma,\ \sin\hat\sigma,\ 0\bigr)^{\!\top},
\end{equation}
proportional to the vessel yaw rate, independent of the shape otherwise, and
identically inert on a straight tow. The block is verified against finite
differences of the executed propagation. Its measured effect on the anchored
normalized error is below $0.2\%$ at every operating point reported in the paper,
which is why the paper reports it as a null and keeps the algebra here.

\subsubsection{Covariance Fusion}

The covariance is fused by a covariance-intersection combination on the pose
block over a $19$-point $\omega$-grid on $[0.05,0.95]$, swept in ascending order
with the incumbent replaced only on a strict decrease of
$\operatorname{tr}P_{\text{fused}}$, so ties resolve to the smallest $\omega$.
The neighbour block is inflated by $a_{\mathrm{pkt}}^2Q_\tau$ with
$Q_\tau=\mathrm{diag}(5\times10^{-3},6\times10^{-2},10^{-3})$ and
$a_{\mathrm{pkt}}$ the realized packet age. After each intersection the
pose$\leftrightarrow$auxiliary cross-covariances are zeroed unconditionally and
the result symmetrized, leaving a block-diagonal positive semidefinite $P$. With
several neighbours the pose blocks are combined pairwise in consumption order,
so the covariance path is not permutation invariant even though the batched mean
is, and cross-neighbour correlations are not modelled. Every measurement update
is Joseph-form.

\subsubsection{Initialization and Packet Contents}

Estimates are initialized against
$P_0=\mathrm{diag}(10^{-4}I_3,4\times10^{-2}I_2,10^{-4},10^{-8},10^{-6},2.5\times10^{-3})$,
and the prior-sampled initializer used for the consistency campaigns draws
$\hat x_0\sim\mathcal{N}(x_0,\gamma^2P_0)$ inside the aligned operational frame.
A transmitted packet carries pose ($3$), shape ($2$), pose-block covariance
($6$) and timestamp ($1$) in double precision, $96$ bytes; the endpoint
correction adds the sender's three-component twist for $120$. The shape field is
transmitted but read by no reported run, so a minimal realization of the rule
needs $80$ bytes and the corrected rule $104$.


\subsection{Simulator and Controller Parameters}

Table~\ref{tab:appconfig} carries the plant, controller and communication
constants a reimplementation needs. The paper's configuration table keeps only
those a reader needs to interpret the results.

\begin{table}[!t]
\centering
\caption{Multibody plant, controller and communication configuration.}
\label{tab:appconfig}
\footnotesize
\renewcommand{\arraystretch}{1.15}
\begin{tabularx}{\columnwidth}{@{}lX@{}}
\toprule
simulator & Drake 1.51.1, SAP, $h=\SI{1}{\milli\second}$ (step sweep $\{0.5,1,2\}$ ms)\\
load & pentagon caisson, $\SI{2500}{\kilogram}$, circumradius $\SI{4}{\meter}$\\
vessels & $N\in\{4,5\}$, cables $\SI{12}{\meter}$, distance-constraint $+$ analytic tension\\
hydrodynamics & linear drag; scripted lateral gust hook\\
control & per vessel, sensor-driven: surge $\SI{800}{\newton}\cdot\min(1,t/\SI{8}{\second})$; yaw $k_h(\theta_{\text{ref}}(t)-\hat\theta_a)+k_c\sin\tilde\sigma_i$ with $k_h=\SI{500}{\newton\meter\per\radian}$, $k_c=\SI{100}{\newton\meter}$, $\hat\theta_a$ the gyro-integrated own heading (\SI{50}{\hertz})\\
fan reference & $\dot\theta_{\text{ref}}=\bar\eta+A_\eta\sin(0.05t)$; $(\bar\eta,A_\eta)=(0.15,0.10)$ maneuvering, $(0.03,0.02)$ floor sweep, $(0,0)$ straight-tow controls [rad\,s$^{-1}$]\\
schedules & dogleg adds $\Delta\theta\cdot\frac12(1-\cos\pi u)$ to $\theta_{\text{ref}}$, $u$ the ramp $(t-t_0)/T$ clamped to $[0,1]$, at $(t_0,T)=(200,60)$ s, $\Delta\theta=60^\circ$; docking deceleration scales surge by $1-(1-f)\frac12(1-\cos\pi u)$ at $(395,20)$ s, $f=0.28$\\
odometry & \SI{50}{\hertz}; surge $\sigma=0.01+0.02|v|$, sway $\sigma=\SI{0.01}{\meter\per\second}$, gyro $\sigma=0.2^\circ\mathrm{s}^{-1}$, gyro-bias RW $0.01^\circ\mathrm{s}^{-1}/\sqrt{\mathrm{s}}$\\
direction & \SI{20}{\hertz}, von Mises $\kappa_{\text{dir}}=1/(1^\circ)^2=3.28\times10^{3}\,\mathrm{rad}^{-2}$, entering as $R=1/\kappa_{\text{dir}}$\\
dock fiducial & \SI{5}{\hertz}, one agent; full $\SEof$ fix, $R_b=\mathrm{diag}(0.05^2,0.05^2,(0.5^\circ)^2)$\\
comms & $C_N$ cycle; send epoch \SI{0.1}{\second}; delay quantum $T_c=\SI{10}{\milli\second}$ with $\tau$ an exact multiple; a packet is consumed only if its stamp strictly exceeds the last consumed on that port\\
drop/jitter & gate per directed edge after the delay line; drop $\sim$ Bernoulli($p$) as an erasure at reception, jitter $\sim\mathcal{U}\{0,\dots,J\}$ extra $T_c$ ticks. Protocol class runs $p=0$, $J=0$; arms at $p\in\{0,0.1,0.3\}$, $J\in\{0,8\}$ are configured but their results are not reported\\
formations & twelve multibody formations drawn once per index, front-arc half-angle $\sim\mathcal{U}(0.7,1.3)$ rad, fan asymmetry $\sim\mathcal{U}(-0.15,0.15)$ rad; every arm sees the same twelve\\
\bottomrule
\end{tabularx}
\end{table}

The reduced plant integrates the constrained shape dynamics directly by
fourth-order Runge--Kutta with declared process noise and a load step taken
exactly on $\SEof$, at $\Delta t=\SI{0.01}{\second}$ and send epoch
$\SI{0.05}{\second}$.


\subsection{Statistical Protocol}

\subsubsection{Resampling Units}

The independent unit differs by campaign and is stated with each result. For the
paired decomposition on the reduced plant it is the formation, of which there are
four; the twenty-four replicates are (formation, seed) pairs nested inside them,
and treating those as independent is what produced the narrower interval the
paper replaces. For the multibody paired decomposition it is the seed. For the
event-level regression it is the run, since events inside a run are serially
correlated. Intervals are percentile bootstraps, per-comparison and unadjusted.

\subsubsection{Fit Forms}

The paired decomposition fits $C(\tau)=c_1\tau+c_2\tau^2$ and
$Q(\tau)=q_2\tau^2+q_3\tau^3$ by ordinary least squares without intercept, both
terms vanishing at $\tau=0$ by construction. The event-level regression fits the
measured transport-induced residual on the first-order prediction through the
origin, and reports the free-intercept fit alongside to show the intercept is not
carrying it.

\subsubsection{Estimator Sensitivity of the Coefficient}

Fitting the reduced-plant coefficient at the replicate level rather than on the
curve of replicate means---either as the mean of twenty-four per-replicate fits
or as one pooled regression over all $144$ cells---returns $c_1=0.05648$ in
every case, identical to the published estimator to five decimals, because the
design is balanced and the fit is linear in the coefficients. Weighting the
pooled fit by the inverse across-replicate variance at each lag, which removes
the largest lag's dominance, moves the point estimate to $0.062$. Every one of
the twenty-four per-replicate fits returns $c_1>0$, over a range $0.015$ to
$0.102$.

\subsubsection{Table of Staleness Objects}

\begin{table}[!t]
\centering
\caption{The staleness objects and their orders in the packet lag $\tau$.
``Sq.?'' marks squared, $\si{\meter\squared}$-scale quantities. The state-level
residual carries both orders---first through estimate-level twist disagreement,
second through smooth motion---and the closed-loop excess is the \emph{sum} of
the cross term and the transport energy, so it has no order of its own.}
\label{tab:taxonomy}
\footnotesize
\setlength{\tabcolsep}{3pt}
\begin{tabularx}{\columnwidth}{@{}lYcl@{}}
\toprule
object & definition & sq.? & $\tau$-order\\
\midrule
transport residual & $\Delta_\tau$, state-level & no & $O(\tau)/O(\tau^2)$\\
cross term & $2\mathbb{E}\langle e_0,\Delta_\tau\rangle$ & scalar & $O(\tau)$\\
transport energy & $\mathbb{E}\|\Delta_\tau\|^2$ & yes & $O(\tau^2)$\\
closed-loop excess & $\Dss-D_{\rm same}(0)$ (stoch.) & yes & cross $+$ energy\\
\bottomrule
\end{tabularx}
\end{table}


\subsection{Secondary Diagnostics}

\subsubsection{Observability}

A Gramian rank test on the nine-state error vector along a recorded transit,
with the transition built by central differences of the executed propagation,
returns rank $5$ of $45$ for the direction channel alone over the five-agent
network, $\delta\sigma_i$ being the observable direction at each agent, and rank
$32$ of the $42$ dimensions surviving the quotient by the gauge when the fusion
residual is included. The unobservable pair is $(\delta\sigma,\delta\eta)$ at
every agent: $\delta\sigma$ because $\hat\sigma$ is reconstructed rather than
propagated and carries nothing forward, $\delta\eta$ because the production
transition disables the shape-motion correction. Enabling those dynamics returns
$\delta\eta$ to the observable subspace. The test characterizes the executed
estimator and establishes no sensor-suite impossibility result.

\subsubsection{Calibration}

Over $n=8$ matched seeds the anchored normalized error has mean $0.122$ (median
$0.126$) on the straight calibration cell and mean $0.418$ (median $0.337$) on
the maneuvering cell. From the innovation side, over $1600$--$2000$ samples per
seed and three seeds per arm, the normalized innovation squared averages $0.930$
on the straight calibration cell, $1.001$ under turning and $0.987$ on the dock
transit, with in-gate fractions $0.958$, $0.947$ and $0.951$ against a nominal
$0.95$. Samples within a window are serially correlated, so these are window
summaries.

\subsubsection{Solver and Calibration Invariance}

The reduced-plant floor exponent is invariant across a $10\times$ integrator-step
range ($1.099$--$1.109$ over $\Delta t\in\{1,2.5,5,10\}\,\si{\milli\second}$) and
invariant to three decimals across $h\in\{0.5,1,2\}\,\si{\milli\second}$ on the
multibody plant. Freezing the fusion covariance, replacing the intersection with
a naive average, and imposing a covariance floor each leave the median floor and
the fitted coefficients bit-identical.

\subsubsection{Timestamp Tolerance}

On the reduced plant at $\tau=\SI{0.4}{\second}$, a Gaussian inter-agent clock
offset with standard deviation $\SI{0.059}{\second}$, or a deterministic edge
mismatch of $\SI{0.123}{\second}$, produces the same disagreement increase as
$10\%$ packet loss.


\subsection{Additional Campaigns}

\subsubsection{Complete-Model Divergence}

The arm reactivating the shape-motion correction together with the levered
attachment diverges on the multibody plant across $n=8$ paired calibration
seeds: relative disagreement $\times19.6\,[14.5,28.7]$, relative drift
$\times31.6\,[16.8,66.3]$, anchored normalized error $\times167\,[87,329]$.
Enabling the levered attachment alone leaves the filter within $1.003$--$1.302$
of the reduced arm on disagreement. This establishes that the implemented
correction is unstable at the reported tuning, not that the rate is dynamically
non-observable.

\subsubsection{Attachment Lever, Matched Fusion}

At matched fusion the levered arm runs $1.30\times$ on the disagreement
functional against $1.13\times$ on pre-anchor drift over $n=16$ maneuvering
seeds (geometric means; per-seed ranges $[0.58,2.20]$ and $[1.11,1.14]$), and on
the straight-tow cell it is free, $1.004\times$ on disagreement and $0.976\times$
on drift. The turn gating is what the shape-to-pose block~\eqref{eq:phigs}
predicts.


\end{document}